\documentclass[12pt]{amsart}
\usepackage{amsmath,amssymb,graphicx,mathrsfs,amsopn,stmaryrd,amsthm,color,bm,extarrows}
\usepackage[lining]{newtxtext}
\usepackage[dvipsnames]{xcolor}
\usepackage[colorlinks=true,citecolor=blue,linkcolor=blue
]{hyperref}
\usepackage[alphabetic,nobysame]{amsrefs}
\renewcommand{\MR}[1]{} \renewcommand{\PrintDOI}[1]{}
\newcommand{\arxiv}[1]{\href{http://arxiv.org/abs/#1}{arXiv:\nolinkurl{#1}}}
\usepackage[english]{babel}
\usepackage{geometry}
\usepackage{collectbox}


\usepackage{tikz}    
\usetikzlibrary{arrows,matrix,decorations.markings,shapes.geometric}   
\usetikzlibrary{decorations.pathreplacing}

\usepackage{xy}
\allowdisplaybreaks
\xyoption{all}
\numberwithin{equation}{section}
\newtheorem{theorem}{Theorem}[section]
\newtheorem{proposition}[theorem]{Proposition}
\newtheorem{lemma}[theorem]{Lemma}
\newtheorem{corollary}[theorem]{Corollary}

\theoremstyle{definition}

\theoremstyle{remark}

\newcommand{\C}{\mathbb{C}}
\newcommand{\Z}{\mathbb{Z}}

\newcommand{\X}{\mathrm{X}}
\newcommand{\Y}{\mathrm{Y}}
\newcommand{\h}{\mathfrak{h}}
\newcommand{\osp}{\mathfrak{osp}}
\newcommand{\gl}{\mathfrak{gl}}
\newcommand{\so}{\mathfrak{o}}
\renewcommand{\sp}{\mathfrak{sp}}
\newcommand{\s}{\mathfrak{s}}
\DeclareMathOperator{\End}{End}
\DeclareMathOperator{\diag}{diag}
\DeclareMathOperator{\ad}{ad}
\DeclareMathOperator{\gr}{gr}
\DeclareMathOperator{\wt}{wt}
\DeclareMathOperator{\hgt}{ht}
\newcommand{\beq}{\begin{equation}}
\newcommand{\eeq}{\end{equation}}
\newcommand{\be}{\begin{equation*}}
\newcommand{\ee}{\end{equation*}}

\newcommand{\sfB}{\mathsf{B}}
\newcommand{\sfC}{\mathsf{C}}
\newcommand{\sfD}{\mathsf{D}}

\newcommand{\rU}{\mathrm{U}}

\newcommand{\gge}{\geqslant}

\title[Representations of super Yangians of types $\sfB$ and $\sfD$]{Finite-dimensional irreducible representations of the super Yangians of types $\sfB$ and $\sfD$}

\author{Binhe Huang}
\address{
Department of Mathematical Sciences, Indiana University Indianapolis, 402
N. Blackford St., LD 270, Indianapolis, IN 46202, USA
}
\email{binhe.huang.math@gmail.com} 

\author{Kang Lu}
\address{
Shenzhen International Center for Mathematics and Department of Mathematics, Southern University of Science and Technology, Shenzhen, China
}
\email{kang.lu.math@gmail.com,luk@sustech.edu.cn} 

\begin{document}
\begin{abstract}
We study finite-dimensional irreducible representations of
the Yangians associated with the orthosymplectic Lie superalgebras
$\osp_{N|2m}$, where $N=2n+1$ with $n\geqslant1$, or $N=2n$ with
$n\geqslant2$. Necessary conditions for an irreducible highest weight
representation to be finite-dimensional were found by Molev and Ragoucy
for $N=2n+1$ and by Molev for $N=2n$, and it was conjectured that these
conditions are also sufficient. We prove both conjectures. Together with
the earlier results for $\osp_{N|2m}$ with $N=1,2,3$, this completes
the classification of finite-dimensional irreducible representations of
the orthosymplectic Yangians. The proof combines the embedding theorems
and odd reflections with the finite-dimensionality of local Weyl modules
over the current Lie superalgebra.
\end{abstract}
\maketitle

\section{Introduction}\label{sec:int}
The finite-dimensional irreducible representations of the Yangians of
simple Lie algebras were classified by Drinfeld~\cite{D} in terms of
Drinfeld polynomials. For $\Y(\gl_2)$, this had been done earlier by
Tarasov~\cite{Tar85}. Since then, extending this classification to
other Yangian-type algebras has been a major theme in representation
theory and quantum integrable systems. For the classical Lie algebras of types
$\sfB$, $\sfC$ and $\sfD$, an independent classification in the R-matrix
presentation was obtained in~\cite{AMR}. In the super setting, the
finite-dimensional irreducible representations of $\Y(\gl_{n|m})$ were
classified by Zhang~\cite{Z96}, with arbitrary parity sequences and odd
reflections further studied in~\cite{Mo22,Lu22}; see also~\cite{LM21}
for related results. By contrast, the
representation theory of the orthosymplectic Yangians associated with
$\osp_{N|2m}$, introduced in the R-matrix presentation by Arnaudon et
al.~\cite{AACFR}, has remained incomplete. The classification
has been established only for $\osp_{1|2m}$~\cite{Mo23a},
$\osp_{2|2m}$~\cite{Mo23b} and $\osp_{3|2m}$~\cite{MR}, that is, for the
types $\sfB(0,m)$, $\sfC(m+1)$ and $\sfB(1,m)$.

Now let $N=2n+1$ with $n\geqslant1$, or $N=2n$ with $n\geqslant2$,
corresponding to types $\sfB(n,m)$ and $\sfD(n,m)$. Every finite-dimensional
irreducible representation of the extended Yangian $\X(\osp_{N|2m})$ is
isomorphic, up to a parity shift, to a highest weight representation
$L(\lambda(u))$ associated with a tuple
\begin{equation}\label{eq:lam}
 \lambda(u)=\big(\lambda_1(u),\dots,\lambda_m(u),\lambda_{m+1}(u),\dots,\lambda_{m+n+1}(u)\big)
\end{equation}
of formal series $\lambda_i(u)\in1+u^{-1}\C[\![u^{-1}]\!]$; see
\cite[Prop.~3.2]{MR} and \cite[Prop.~3.2]{Mo25}. Using embedding
theorems and odd reflections, Molev and Ragoucy~\cite{MR} (for
$N=2n+1$) and Molev~\cite{Mo25} (for $N=2n$) established necessary
conditions for $L(\lambda(u))$ to be finite-dimensional and conjectured
that these conditions are also sufficient. The sufficiency was verified
in~\cite{MR} for $n=1$, for linear highest weights and for generic
highest weights, and in~\cite{Mo25} for a class of linear highest
weights, while the general case has remained open. In this paper, we prove both conjectures. Combined with~\cite{Mo23a,Mo23b,MR,Mo25},
this completes the classification of finite-dimensional irreducible
representations for all orthosymplectic super Yangians, and together
with~\cite{Z96} completes the classification for both the general linear
and orthosymplectic super Yangians.

To state the main theorems, recall the odd reflections of~\cite{Mo22,Lu22}.
They apply to pairs $(\alpha(u),\beta(u))$ of formal series of the form
\begin{equation}\label{eq:ab}
 \begin{aligned}
 \alpha(u)&=(1+\alpha_1u^{-1})\dots(1+\alpha_pu^{-1})\,\gamma(u),\\
 \beta(u)&=(1+\beta_1u^{-1})\dots(1+\beta_pu^{-1})\,\gamma(u),
 \end{aligned}
\end{equation}
for some $p\in\Z_{\gge 0}$ and $\alpha_i,\beta_j\in\C$ (possibly zero),
where $\alpha_i\neq\beta_j$ for all $i,j$, and
$\gamma(u)\in1+u^{-1}\C[\![u^{-1}]\!]$. Such a presentation exists if and
only if $\alpha(u)/\beta(u)$ is a rational function in $u^{-1}$, and
then it is unique up to the order of the parameters. The odd reflection
is the transformation
\begin{equation}\label{eq:or}
 \big(\alpha(u),\beta(u)\big)\mapsto\big(\beta^{[1]}(u),\alpha^{[1]}(u)\big),
\end{equation}
where
\begin{equation}\label{eq:or1}
 \begin{aligned}
 \alpha^{[1]}(u)&=\big(1+(\alpha_1+1)u^{-1}\big)\dots\big(1+(\alpha_p+1)u^{-1}\big)\,\gamma(u),\\
 \beta^{[1]}(u)&=\big(1+(\beta_1+1)u^{-1}\big)\dots\big(1+(\beta_p+1)u^{-1}\big)\,\gamma(u).
 \end{aligned}
\end{equation}
Given a tuple~\eqref{eq:lam}, set $\lambda_m^{[0]}(u)=\lambda_m(u)$ and
determine the series $\lambda^{[1]}_{m+j}(u)$ and $\lambda^{[j]}_m(u)$
recursively by applying~\eqref{eq:or}:
\begin{equation}\label{eq:ch}
 \big(\lambda_m^{[j-1]}(u),\lambda_{m+j}(u)\big)\mapsto
 \big(\lambda^{[1]}_{m+j}(u),\lambda^{[j]}_m(u)\big),
\end{equation}
where $j=1,\dots,n$ if $N=2n+1$, and $j=1,\dots,n-1$ if $N=2n$.
This is well defined as long as the ratios
$\lambda_m^{[j-1]}(u)/\lambda_{m+j}(u)$ are rational, which is
guaranteed by the conditions below; cf.~\cite[(1.4), (1.5)]{MR} and
\cite[(3.24), (3.25)]{Mo25}.

\begin{theorem}\label{thm:B}
Let $N=2n+1$. The representation $L(\lambda(u))$ of
$\X(\osp_{2n+1|2m})$ is finite-dimensional if and only if
$\lambda_m(u)/\lambda_{m+1}(u)$ is a rational function in $u^{-1}$ and
there exist monic polynomials $P_1(u),\dots,P_{m+n}(u)$ in $u$ such that
\begin{align}
 \frac{\lambda_{i+1}(u)}{\lambda_i(u)}&=\frac{P_i(u+1)}{P_i(u)}
   \qquad\text{for}\quad i=1,\dots,m-1,\label{eq:B1}\\
 \frac{\lambda_j(u)}{\lambda_{j+1}(u)}&=\frac{P_j(u+1)}{P_j(u)}
   \qquad\text{for}\quad j=m+1,\dots,m+n-1,\label{eq:B2}\\
 \frac{\lambda_{m+n}(u)}{\lambda_{m+n+1}(u)}&=\frac{P_{m+n}(u+\tfrac12)}{P_{m+n}(u)},\label{eq:B3}\\
 \frac{\lambda_{m+n+1}(u)}{\lambda^{[n]}_m(u)}&=\frac{P_m(u+1)}{P_m(u)}.\label{eq:B4}
\end{align}
\end{theorem}

For $N=2n$, we have $m+n+1=(m+n)'$ in the notation of
Section~\ref{sec:def}, and we write $\lambda_{(m+n)'}(u)$ for
$\lambda_{m+n+1}(u)$. For two formal series
$\lambda(u),\mu(u)\in1+u^{-1}\C[\![u^{-1}]\!]$, we write
$\lambda(u)\to\mu(u)$, or $\mu(u)\leftarrow\lambda(u)$, if
\[
 \frac{\lambda(u)}{\mu(u)}=\frac{P(u+1)}{P(u)}
\]
for a monic polynomial $P(u)$ in $u$. Furthermore, following
\cite[(3.21)]{Mo25}, we write
\begin{equation}\label{eq:dd}
 \lambda_2(u)\rightrightarrows\lambda_1(u)\leftleftarrows\lambda_{2'}(u)
\end{equation}
if the irreducible highest weight representation
$L(\lambda_1(u),\lambda_2(u),\lambda_{2'}(u))$ of the extended Yangian
$\X(\osp_{2|2})$ associated with the parity sequence $10$ is
finite-dimensional. The explicit form of \eqref{eq:dd} from \cite[Cor.~3.5,
Remark~3.6]{Mo25} is recalled in Section~\ref{sec:pfD}.

\begin{theorem}\label{thm:D}
Let $N=2n$ with $n\geqslant2$. The representation $L(\lambda(u))$ of
$\X(\osp_{2n|2m})$ is finite-dimensional if and only if
$\lambda_m(u)/\lambda_{m+1}(u)$ is a rational function in $u^{-1}$ and
the following conditions hold:
\begin{gather}
 \lambda_1(u)\leftarrow\lambda_2(u)\leftarrow\cdots\leftarrow\lambda_m(u),\label{eq:D1}\\
 \begin{array}{ccccccc}
 \lambda_{m+1}(u)&\to&\cdots&\to&\lambda_{m+n-1}(u)&\to&\lambda_{m+n}(u)\\
 &&&&\downarrow&&\\
 &&&&\lambda_{(m+n)'}(u)&&
 \end{array}\label{eq:D2}\\
 \lambda_{m+n}(u)\rightrightarrows\lambda^{[n-1]}_m(u)\leftleftarrows\lambda_{(m+n)'}(u).\label{eq:D3}
\end{gather}
\end{theorem}

The necessity of the conditions in Theorems~\ref{thm:B} and~\ref{thm:D}
was proved in \cite[Thm.~1.1]{MR} and \cite[Thm.~3.7]{Mo25}. Here we
prove their sufficiency, settling \cite[Conj.~1.2]{MR} and
\cite[Conj.~3.8]{Mo25}. Moreover, these
conditions are invariant under simultaneously multiplying all series
$\lambda_i(u)$ by a common series $f(u)\in1+u^{-1}\C[\![u^{-1}]\!]$, which
corresponds to twisting $L(\lambda(u))$ by the
automorphism~\eqref{eq:aut}. Since the Yangian $\Y(\osp_{N|2m})$ can be
regarded as the quotient of $\X(\osp_{N|2m})$ by the relation $c(u)=1$,
and every $L(\lambda(u))$ can be uniquely twisted so that $c(u)$ acts as $1$ (see
the proof of Proposition~\ref{prop:int}), Theorems~\ref{thm:B}
and~\ref{thm:D} also yield the classification of finite-dimensional
irreducible representations of $\Y(\osp_{N|2m})$.

In the cases treated in~\cite{Mo25,MR}, sufficiency is proved by
realizing $L(\lambda(u))$ as a subquotient of a tensor product of
representations with linear highest weights. This requires splitting
the highest weight into linear ones satisfying the necessary
conditions, and beyond $n=1$ such a splitting need not exist; see
\cite[Remark~5.1]{MR} for an example with $\osp_{5|2}$. Instead of tensor products, we give a direct proof that applies to both
$\sfB(n,m)$ and $\sfD(n,m)$. First, we establish a general
finite-dimensionality criterion (Proposition~\ref{prop:int}): an
irreducible highest weight module $L(\lambda(u))$ with highest vector
$\xi$ is finite-dimensional provided that the negative simple root
vectors of the even subalgebra $\so_N\oplus\sp_{2m}$ act nilpotently on
$\xi$. After twisting by a suitable automorphism~\eqref{eq:aut} to pass to $\Y(\osp_{N|2m})$,
the loop filtration realizes the associated graded space of
$L(\lambda(u))$ as a quotient of a local Weyl module over the current
Lie superalgebra $\osp_{N|2m}[z]$, whose finite-dimensionality follows
from a theorem of Bagci, Calixto and Macedo~\cite[Thm.~8.13]{BCM} (cf.~\cite{CP,TG}
in the non-super case).

Verifying the nilpotency condition for the simple roots of $\so_N$ and
the roots $\delta_i-\delta_{i+1}$ of $\sp_{2m}$ reduces directly to the
Levi-type subalgebras $\X(\so_N)$ and $\Y(\gl_{0|2})$, in the same way
as in the proofs of the necessity in~\cite{Mo25,MR}. The main subtlety
is the remaining simple root $2\delta_m$ of $\sp_{2m}$, which is not a
simple root of $\osp_{N|2m}$ in the standard parity sequence. We reach
it by applying a sequence of odd reflections to shift $\delta_m$ towards the
end of the parity sequence, producing a new highest vector $\zeta$ for a
parity sequence ending in $1$ (if $N=2n+1$) or $10$ (if $N=2n$).
Conditions~\eqref{eq:B4} and~\eqref{eq:D3} ensure that the cyclic span
of $\zeta$ under the embedded subalgebra $\X(\osp_{1|2})$ or
$\X(\osp_{2|2})$ is finite-dimensional, so that the root vector of
$-2\delta_m$ acts nilpotently on $\zeta$. Then local nilpotency of its
adjoint action on $\X(\osp_{N|2m})$ transfers nilpotency back to
$\xi$. In the necessity proofs of~\cite{Mo25,MR}, the representation $L(\lambda(u))$ is assumed to be
finite-dimensional, so that these cyclic spans are finite-dimensional
highest weight modules, and the odd reflection formulas are established
under this assumption. For the proof of sufficiency, we show that the
cyclic spans themselves are irreducible and that the odd reflections
apply to any irreducible highest weight modules satisfying the rationality hypotheses; see
Propositions~\ref{prop:cs} and~\ref{prop:or}.

The paper is organized as follows. In Section~\ref{sec:def} we recall
the definitions of the extended Yangians, the embedding theorem, the
Gauss decomposition and the loop filtration. In Section~\ref{sec:hw} we
study highest weight representations, identify the cyclic spans of the
highest vector under Levi-type subalgebras, and establish the odd
reflections in the generality needed for our proof. Section~\ref{sec:fd}
proves the finite-dimensionality criterion 
and its immediate consequences. The proofs of Theorems~\ref{thm:B}
and~\ref{thm:D} are completed in Section~\ref{sec:pf}.

\medskip 

\noindent
\textbf{Acknowledgments.} KL thanks Alexander Molev for insightful
discussions during Molev's visit to SUSTech. The results of this paper were obtained through interaction with ChatGPT 6.0 Astra (OpenAI),
and the authors verified all results and proofs independently. The paper was written by the
authors, with the assistance of AI tools in editing the exposition. The authors take full
responsibility for its content.

\section{Definitions and preliminaries}\label{sec:def}

\subsection{Extended Yangians}\label{sec:X}
Throughout the paper, $m$ and $n$ are positive integers, and either
$N=2n+1$, or $N=2n$ and $n\geqslant2$. Consider the parity sequences
$\s=\s_1\dots\s_{m+n}$ of length $m+n$, where each term $\s_i$ is $0$
or $1$, and the total number of zeros is $n$. If $N=2n+1$, we also set
$\s_{m+n+1}=0$ and regard this as an additional entry of $\s$ which will
not vary. The standard sequence $\s^{\rm st}=1\dots1\,0\dots0$ is
defined by $\s_i=1$ for $i=1,\dots,m$ and $\s_i=0$ for
$i=m+1,\dots,m+n$.

Suppose that a parity sequence $\s$ is fixed. We will write $\bar\imath$
for its $i$-th term $\s_i$. Introduce the involution
$i\mapsto i'=N+2m-i+1$ on the set $\{1,2,\dots,N+2m\}$ and set
$\overline{i'}=\bar\imath$ for $i=1,\dots,m+n$. Consider the
$\Z_2$-graded vector space $\C^{N|2m}$ with the basis
$e_1,e_2,\dots,e_{1'}$, where the parity of $e_i$ is $\bar\imath\mod2$.
Accordingly, the endomorphism algebra $\End\C^{N|2m}$ is
$\Z_2$-graded, and the parity of the matrix unit $e_{ij}$ is
$\bar\imath+\bar\jmath\mod2$.

We will consider even square matrices with entries in $\Z_2$-graded
algebras. Thus their $(i,j)$ entries have parity $\bar\imath+\bar\jmath\mod2$.
The algebra of even matrices over a superalgebra $\mathcal A$ will be identified with the even subalgebra of $\End\C^{N|2m}\otimes\mathcal A$, so that a matrix
$A=[a_{ij}]$ is regarded as the element
\[
 A=\sum_{i,j=1}^{1'}e_{ij}\otimes a_{ij}(-1)^{\bar\imath\bar\jmath+\bar\jmath}
 \in\End\C^{N|2m}\otimes\mathcal A.
\]
The matrix super-transposition $t$ is defined by
$(A^t)_{ij}=a_{j'i'}(-1)^{\bar\imath\bar\jmath+\bar\jmath}\theta_i\theta_j$,
where for $i=1,\dots,1'$ we set $\theta_i=-1$ if $i>m+n$ and
$\bar\imath=1$, and $\theta_i=1$ otherwise.

A basis of the general linear Lie superalgebra $\gl_{N|2m}^{\s}$ is formed by
the elements $E_{ij}$ of parity $\bar\imath+\bar\jmath\mod2$, where
$1\leqslant i,j\leqslant1'$, with the commutation relations
\[
 [E_{ij},E_{kl}]=\delta_{kj}E_{il}-\delta_{il}E_{kj}(-1)^{(\bar\imath+\bar\jmath)(\bar k+\bar l)}.
\]
The orthosymplectic Lie superalgebra $\osp^{\s}_{N|2m}$ is the
subalgebra of $\gl_{N|2m}^{\s}$ spanned by the elements
\[
 F_{ij}=E_{ij}-E_{j'i'}(-1)^{\bar\imath\bar\jmath+\bar\imath}\theta_i\theta_j.
\]
Note that $\osp^{\s}_{N|2m}$ with different parity sequences ${\s}$ are isomorphic. In particular, we write $\osp_{N|2m}=\osp^{\s^{\rm st}}_{N|2m}$. Introduce the permutation operator $P$
and the operator $Q$ by
\[
 P=\sum_{i,j=1}^{1'}e_{ij}\otimes e_{ji}(-1)^{\bar\jmath},\qquad
 Q=\sum_{i,j=1}^{1'}e_{ij}\otimes e_{i'j'}(-1)^{\bar\imath\bar\jmath}\theta_i\theta_j.
\]
The R-matrix associated with $\osp^{\s}_{N|2m}$ is the rational
function in $u$ given by
\[
 R(u)=1-\frac{P}{u}+\frac{Q}{u-\kappa},\qquad\kappa=\tfrac12 N-m-1.
\]
Following~\cite{AACFR}, we define the extended Yangian
$\X(\osp^{\s}_{N|2m})$ as the $\Z_2$-graded algebra with generators
$t_{ij}^{(r)}$ of parity $\bar\imath+\bar\jmath\mod2$, where
$1\leqslant i,j\leqslant1'$ and $r=1,2,\dots$, subject to the following
defining relations. Introduce the formal series
\begin{equation}\label{eq:ser}
 t_{ij}(u)=\delta_{ij}+\sum_{r=1}^{\infty}t_{ij}^{(r)}u^{-r}
 \in\X(\osp^{\s}_{N|2m})[\![u^{-1}]\!]
\end{equation}
and combine them into the matrix $T(u)=[t_{ij}(u)]$. Set
\[
 T_1(u)=\sum_{i,j=1}^{1'}e_{ij}\otimes1\otimes t_{ij}(u)(-1)^{\bar\imath\bar\jmath+\bar\jmath}
 \qquad\text{and}\qquad
 T_2(u)=\sum_{i,j=1}^{1'}1\otimes e_{ij}\otimes t_{ij}(u)(-1)^{\bar\imath\bar\jmath+\bar\jmath}.
\]
The defining relations take the form of the $RTT$-relation
\begin{equation}\label{eq:rtt}
 R(u-v)\,T_1(u)\,T_2(v)=T_2(v)\,T_1(u)\,R(u-v).
\end{equation}
We will write $\X(\osp_{N|2m})$ for the extended Yangian associated with
the standard parity sequence.

The extended Yangians associated with different parity sequences are
isomorphic. To fix the isomorphisms, let $\sigma=\sigma_\s$ be the
permutation of $\{1,\dots,1'\}$ determined by the following conditions:
\begin{itemize}
\item $\sigma$ maps the set $\{i\leqslant m+n\mid\bar\imath=1\}$ onto
$\{1,\dots,m\}$ and the set $\{i\leqslant m+n\mid\bar\imath=0\}$ onto
$\{m+1,\dots,m+n\}$, both in the increasing way;
\item $\sigma(i')=\sigma(i)'$
for $i=1,\dots,m+n$;  
\item and $\sigma(m+n+1)=m+n+1$ if $N=2n+1$.
\end{itemize}   
Then
$\sigma$ takes the parities, the involution $i\mapsto i'$ and the signs
$\theta_i$ for $\s$ to those for $\s^{\rm st}$. Hence the R-matrices
for $\s$ and $\s^{\rm st}$ are related by the corresponding permutation
of the basis vectors, and the mapping
\begin{equation}\label{eq:vs}
 \varsigma_\s:t_{ij}(u)\mapsto t_{\sigma(i),\sigma(j)}(u),
 \qquad 1\leqslant i,j\leqslant1',
\end{equation}
defines an isomorphism $\varsigma_\s:\X(\osp^{\s}_{N|2m})\to\X(\osp_{N|2m})$.
Given an $\X(\osp_{N|2m})$-module $V$, we denote by $V^{\s}$ the
$\X(\osp^{\s}_{N|2m})$-module obtained by composing the action of
$\X(\osp_{N|2m})$ on $V$ with $\varsigma_\s$; cf.~\cite[Sec.~3.1]{Mo25}.

The product $T(u-\kappa)\,T^t(u)$ is a scalar matrix with
\begin{equation}\label{eq:cen}
 T(u-\kappa)\,T^t(u)=c(u)1,
\end{equation}
where $c(u)=1+c^{(1)}u^{-1}+c^{(2)}u^{-2}+\cdots$ is a series in
$u^{-1}$ whose coefficients belong to the center of
$\X(\osp^{\s}_{N|2m})$; see \cite[Thm.~3.1]{AACFR}. The isomorphism $\varsigma_\s$ maps
$c(u)$ to the corresponding series for $\X(\osp_{N|2m})$. For every
series $f(u)\in1+u^{-1}\C[\![u^{-1}]\!]$, the mapping
\begin{equation}\label{eq:aut}
 t_{ij}(u)\mapsto f(u)\,t_{ij}(u)
\end{equation}
defines an automorphism of $\X(\osp^{\s}_{N|2m})$, which takes $c(u)$
to $f(u-\kappa)f(u)c(u)$. The Yangian $\Y(\osp_{N|2m})$ is defined as
the subalgebra of $\X(\osp_{N|2m})$ which consists of the elements
stable under all automorphisms~\eqref{eq:aut}. It can also be regarded
as the quotient of $\X(\osp_{N|2m})$ by the relation $c(u)=1$; see
\cite[Sec.~2]{MR} and \cite[Sec.~3.2]{FT}. Under this quotient identification, we retain the same notation $t^{(r)}_{ij}$ for the images of the generators in $\Y(\osp_{N|2m})$.

\subsection{Defining relations and embeddings}\label{sec:rel}
In terms of the generating series~\eqref{eq:ser} and the
super-commutator $[x,y]=xy-yx(-1)^{|x||y|}$, the $RTT$-relation~\eqref{eq:rtt}
takes the following form for all $1\leqslant i,j,k,l\leqslant1'$:
\begin{equation}\label{eq:rel0}
\begin{aligned}
 \big[t_{ij}(u),t_{kl}(v)\big]
 &= \frac{(-1)^{\bar\imath\bar\jmath+\bar\imath\bar k+\bar\jmath\bar k}}
          {u-v}
    \big(t_{kj}(u)\,t_{il}(v)-t_{kj}(v)\,t_{il}(u)\big) \\
 &\quad
    - \frac{\delta_{k,i'}}{u-v-\kappa}
      \sum_{p=1}^{1'}
      (-1)^{\bar\imath+\bar\imath\bar\jmath+\bar\jmath\bar p}\,
      \theta_i\theta_p\,t_{pj}(u)\,t_{p'l}(v) \\
 &\quad
    + \frac{\delta_{l,j'}}{u-v-\kappa}
      \sum_{p=1}^{1'}
      (-1)^{\bar\imath\bar k+\bar\jmath\bar k+\bar\imath\bar p}\,
      \theta_{j'}\theta_{p'}\,t_{kp'}(v)\,t_{ip}(u);
\end{aligned}
\end{equation}
see \cite[(2.7)]{MR} and \cite[(2.6)]{Mo25}.
In particular, if $k\neq i'$
and $l\neq j'$, then
\begin{equation}\label{eq:rel}
 \big[t_{ij}(u),t_{kl}(v)\big]=\frac{1}{u-v}
 \big(t_{kj}(u)\,t_{il}(v)-t_{kj}(v)\,t_{il}(u)\big)
 (-1)^{\bar\imath\bar\jmath+\bar\imath\bar k+\bar\jmath\bar k}.
\end{equation}

A version of the PBW theorem holds for the
extended Yangian $\X(\osp^{\s}_{N|2m})$ with an arbitrary parity
sequence $\s$; see \cite[Cor.~3.34]{FT}, and cf.~\cite[Thm.~3.3]{AACFR}
for the quotient by the relation $c(u)=1$ in the case of the standard
parity sequence. It states that $\X(\osp^{\s}_{N|2m})$
is generated by the coefficients of the series $c(u)$ and $t_{ij}(u)$
with $j\leqslant i'$ if $\bar\imath=1$ and $j<i'$ if $\bar\imath=0$, and
that, given any total ordering on the set of these generators, the
ordered monomials with the powers of odd generators not exceeding $1$
form a basis of the algebra. As a consequence, the universal enveloping
algebra $\rU(\osp^{\s}_{N|2m})$ can be regarded as a subalgebra of
$\X(\osp^{\s}_{N|2m})$ via the embedding
\begin{equation}\label{eq:uemb}
 F_{ij}\mapsto\tfrac12\big(t^{(1)}_{ij}-t^{(1)}_{j'i'}(-1)^{\bar\imath\bar\jmath+\bar\jmath}\theta_i\theta_j\big)(-1)^{\bar\imath};
\end{equation}
cf.~\cite[(2.10)]{MR}. We will always regard $\osp^{\s}_{N|2m}$ as a
subalgebra of $\X(\osp^{\s}_{N|2m})$ in this way. By the properties of
$\sigma$ in Section~\ref{sec:X}, the isomorphism $\varsigma_\s$ then
maps $F_{ij}$ to $F_{\sigma(i),\sigma(j)}$. Taking the coefficients of
$u^{-1}$ in~\eqref{eq:cen}, we find
$t^{(1)}_{ij}+t^{(1)}_{j'i'}(-1)^{\bar\imath\bar\jmath+\bar\jmath}\theta_i\theta_j=\delta_{ij}c^{(1)}$,
and so~\eqref{eq:uemb} can be written as
\begin{equation}\label{eq:uemb2}
 F_{ij}\mapsto(-1)^{\bar\imath}\big(t^{(1)}_{ij}-\tfrac12\,\delta_{ij}\,c^{(1)}\big).
\end{equation}
In particular, in the Yangian $\Y(\osp_{N|2m})$ we have
$F_{ij}=(-1)^{\bar\imath}t^{(1)}_{ij}$.

For $1\leqslant p<q\leqslant m+n$ consider the Yangian
$\Y(\gl^{\s_p\dots\s_q})$ of the general linear Lie superalgebra
associated with the parity sequence $\s_p\dots\s_q$; see~\cite{N,Mo22}. It is generated by elements $\bar t^{(r)}_{ij}$ of
parity $\bar\imath+\bar\jmath\mod2$, where $p\leqslant i,j\leqslant q$
and $r=1,2,\dots$, and the defining relations can be written in terms of
the series $\bar t_{ij}(u)=\delta_{ij}+\sum_{r\geqslant1}\bar t^{(r)}_{ij}u^{-r}$
as
\begin{equation}\label{eq:glrel}
 \big[\bar t_{ij}(u),\bar t_{kl}(v)\big]=\frac{1}{u-v}
 \big(\bar t_{kj}(u)\,\bar t_{il}(v)-\bar t_{kj}(v)\,\bar t_{il}(u)\big)
 (-1)^{\bar\imath\bar\jmath+\bar\imath\bar k+\bar\jmath\bar k}.
\end{equation}
In the notation of~\cite{Mo25,MR}, we have
$\Y(\gl^{10})=\Y(\gl_{1|1})$ and $\Y(\gl^{11})=\Y(\gl_{0|2})$. Since
$i'\geqslant1'+1-m-n>m+n\geqslant q$ for $p\leqslant i\leqslant q$,
relation~\eqref{eq:rel} applies to all $i,j,k,l\in\{p,\dots,q\}$.
Therefore the mapping
\begin{equation}\label{eq:glemb}
 \bar t_{ij}(u)\mapsto t_{ij}(u),\qquad p\leqslant i,j\leqslant q,
\end{equation}
defines a homomorphism
$\Y(\gl^{\s_p\dots\s_q})\to\X(\osp^{\s}_{N|2m})$; cf.~\cite[(3.6)]{Mo25}.

The definitions of Section~\ref{sec:X} make sense also when $m=0$ or
$N\in\{0,1,2\}$, and such algebras will occur as the smaller algebras in
the embeddings below. In particular, for $m=0$ we get the extended
Yangian $\X(\so_N)$ of~\cite{AMR}, and the algebras $\X(\osp_{1|2})$ and
$\X(\osp_{2|2})$ will be used in Section~\ref{sec:pf}.

For a parity sequence $\s=0\s'$ which begins with $0$, consider the
extended Yangian $\X(\osp^{\s'}_{N-2|2m})$, and for a parity sequence
$\s=1\s'$ which begins with $1$, consider the extended Yangian
$\X(\osp^{\s'}_{N|2m-2})$. In both cases, let the indices of the
generators $t^{(r)}_{ij}$ of these algebras range over the set
$2\leqslant i,j\leqslant2'$. The mapping
\begin{equation}\label{eq:emb}
 t_{ij}(u)\mapsto t_{ij}(u)-t_{i1}(u)\,t_{11}(u)^{-1}\,t_{1j}(u),
 \qquad 2\leqslant i,j\leqslant2',
\end{equation}
defines injective homomorphisms
\[
 \X(\osp^{\s'}_{N-2|2m})\hookrightarrow\X(\osp^{\s}_{N|2m})
 \qquad\text{and}\qquad
 \X(\osp^{\s'}_{N|2m-2})\hookrightarrow\X(\osp^{\s}_{N|2m})
\]
in the cases $\s=0\s'$ and $\s=1\s'$, respectively. This was proved in
\cite[Thm.~3.1]{Mo24} for the standard parity sequence, and in
\cite[Thm.~3.47]{FT} for arbitrary parity sequences.

\subsection{Gauss decomposition}\label{sec:gauss}
Fix a parity sequence $\s$. The Gauss decomposition of the matrix
$T(u)$ has the form
\begin{equation}\label{eq:gd}
 T(u)=F(u)\,H(u)\,E(u),
\end{equation}
where $F(u)$, $H(u)$ and $E(u)$ are uniquely determined matrices of the
form
\[
 F(u)=\begin{bmatrix}1&0&\dots&0\\ f_{21}(u)&1&\dots&0\\
 \vdots&\vdots&\ddots&\vdots\\ f_{1'1}(u)&f_{1'2}(u)&\dots&1\end{bmatrix},
 \qquad
 E(u)=\begin{bmatrix}1&e_{12}(u)&\dots&e_{11'}(u)\\ 0&1&\dots&e_{21'}(u)\\
 \vdots&\vdots&\ddots&\vdots\\ 0&0&\dots&1\end{bmatrix},
\]
and $H(u)=\diag\big[h_1(u),\dots,h_{1'}(u)\big]$. Here the products are
the ordinary matrix products, so that
\begin{equation}\label{eq:gd2}
 t_{ij}(u)=\sum_{k=1}^{\min(i,j)}f_{ik}(u)\,h_k(u)\,e_{kj}(u),
 \qquad f_{kk}(u)=e_{kk}(u)=1.
\end{equation}

The entries of $F(u)$, $H(u)$ and $E(u)$ are expressed by
quasideterminant formulas~\cite{GR}; see also \cite[Sec.~4]{Mo24}.
Recall that for a block matrix
$\begin{bmatrix}B&c\\ d&a\end{bmatrix}$ over an associative algebra,
where $B$ is an invertible square matrix, $c$ is a column, $d$ is a row
and $a$ is an element, the quasideterminant with respect to the entry
$a$ is
\[
 \begin{vmatrix}B&c\\ d&\boxed{a}\end{vmatrix}=a-d\,B^{-1}c.
\]
For $0\leqslant s<\min(i,j)$ set
\begin{equation}\label{eq:qd}
 t^{[s]}_{ij}(u)=
 \begin{vmatrix}
 t_{11}(u)&\dots&t_{1s}(u)&t_{1j}(u)\\
 \vdots&&\vdots&\vdots\\
 t_{s1}(u)&\dots&t_{ss}(u)&t_{sj}(u)\\
 t_{i1}(u)&\dots&t_{is}(u)&\boxed{t_{ij}(u)}
 \end{vmatrix},
\end{equation}
so that $t^{[0]}_{ij}(u)=t_{ij}(u)$. 

\begin{lemma}\label{lem:qd}
For $0\leqslant s<\min(i,j)$ we have
\[
 t^{[s]}_{ij}(u)=\sum_{k=s+1}^{\min(i,j)}f_{ik}(u)\,h_k(u)\,e_{kj}(u).
\]
In particular, for $i<j$,
\begin{equation}\label{eq:hef}
 h_i(u)=t^{[i-1]}_{ii}(u),\qquad
 e_{ij}(u)=h_i(u)^{-1}\,t^{[i-1]}_{ij}(u),\qquad
 f_{ji}(u)=t^{[i-1]}_{ji}(u)\,h_i(u)^{-1}.
\end{equation}
\end{lemma}

\begin{proof}
Put $\mathbf I=\{1,\dots,s\}$ and $\mathbf J=\{s+1,\dots,1'\}$. For a matrix $A$ we
denote by $A_{\mathbf I\mathbf J}$ its submatrix formed by the rows in $\mathbf I$ and the
columns in $\mathbf J$, and similarly for other pairs of index sets. For simplicity, we omit
the argument $u$. Taking the Schur complement of $T_{\mathbf I\mathbf I}$ in the block
Gauss decomposition $T=FHE$ gives
\[
 \big[t^{[s]}_{ij}\big]_{i,j\in \mathbf J}
 =T_{\mathbf J\mathbf J}-T_{\mathbf J\mathbf I}\,T_{\mathbf I\mathbf I}^{-1}\,T_{\mathbf I\mathbf J}
 =F_{\mathbf J\mathbf J}\,H_{\mathbf J\mathbf J}\,E_{\mathbf J\mathbf J}.
\]
Taking the $(i,j)$ entry gives the asserted sum. The formulas
in~\eqref{eq:hef} follow by setting $s=i-1$.
\end{proof}

\begin{corollary}\label{cor:emb}
Let $0\leqslant s<m+n$, where $s\leqslant m+n-2$ if $N=2n$. Let $m^\circ$
and $n^\circ$ be the numbers of ones and zeros in the sequence
$\s_{s+1}\dots\s_{m+n}$, and put $N^\circ=N-2(n-n^\circ)$. The composition
of $s$ embeddings of the form~\eqref{eq:emb} is the injective
homomorphism
\begin{equation}\label{eq:embs}
 \X(\osp^{\s_{s+1}\dots\s_{m+n}}_{N^\circ|2m^\circ})\hookrightarrow\X(\osp^{\s}_{N|2m}),
 \qquad t_{ij}(u)\mapsto t^{[s]}_{ij}(u),\qquad s+1\leqslant i,j\leqslant(s+1)',
\end{equation}
where the indices of the generators of the first algebra range over the
set $\{s+1,\dots,(s+1)'\}$. It maps the series $h_i(u)$, $e_{ij}(u)$ and
$f_{ji}(u)$ of the first algebra to the series of
$\X(\osp^{\s}_{N|2m})$ denoted by the same symbols. Moreover,
\begin{equation}\label{eq:emb1}
 t^{(1)}_{ij}\mapsto t^{(1)}_{ij},\qquad s+1\leqslant i,j\leqslant(s+1)'.
\end{equation}
\end{corollary}

\begin{proof}
Put $\mathbf J=\{s+1,\dots,(s+1)'\}$. By \cite[(3.43)--(3.46), Thm.~3.47 and
Remark~3.49(a)]{FT}, the composition of the $s$ embeddings sends the
generator matrix of the first algebra to
$F_{\mathbf J\mathbf J}(u)\,H_{\mathbf J\mathbf J}(u)\,E_{\mathbf J\mathbf J}(u)$. By Lemma~\ref{lem:qd}, the $(i,j)$
entry of this matrix is $t^{[s]}_{ij}(u)$, and its Gauss factors give
the asserted images of the series $h_i(u)$, $e_{ij}(u)$ and $f_{ji}(u)$ by the uniqueness of the Gauss decomposition.
The last statement about~\eqref{eq:emb1} is clear from \eqref{eq:qd}.
\end{proof}

Besides the series $e_{i,i+1}(u)$ and $f_{i+1,i}(u)$ with
$i=1,\dots,m+n-1$, we will often use the series
\begin{equation}\label{eq:sim}
 \begin{cases}
 e_{m+n,m+n+1}(u)\ \text{and}\ f_{m+n+1,m+n}(u)&\text{if $N=2n+1$, or $N=2n$ and $\overline{m+n}=1$},\\
 e_{m+n-1,m+n+1}(u)\ \text{and}\ f_{m+n+1,m+n-1}(u)&\text{if $N=2n$ and $\overline{m+n}=0$}.
 \end{cases}
\end{equation} Let $\X^{>}$, $\X^{<}$ and
$\X^{0}$ be the subalgebras of $\X(\osp^{\s}_{N|2m})$ generated by the
coefficients of all series $e_{ij}(u)$ with $i<j$, all series $f_{ji}(u)$
with $i<j$, and all series $h_i(u)$, respectively. We will use the
following two properties:
\begin{enumerate}
\item[(G1)] the subalgebra $\X^{>}$ is generated by the coefficients of
the series $e_{i,i+1}(u)$ with $1\leqslant i<m+n$ and of the first series
in~\eqref{eq:sim}, and the subalgebra $\X^{<}$ is generated by the
coefficients of the series $f_{i+1,i}(u)$ with $1\leqslant i<m+n$ and of
the second series in~\eqref{eq:sim}; see \cite[Sec.~4.1--4.3]{FT};
\item[(G2)] the multiplication map
$\X^{<}\otimes\X^{0}\otimes\X^{>}\to\X(\osp^{\s}_{N|2m})$ is surjective;
this follows from the PBW basis in~\cite[Cor.~3.34]{FT} and the proof
of~\cite[Thm.~6.33]{FT}, ordering the coefficients of the series
$f_{ji}(u)$ first and those of the series $e_{ij}(u)$ last.
\end{enumerate}

\subsection{Weights and roots}\label{sec:wt}
Fix a parity sequence $\s$ and let $\h$ be the Cartan subalgebra of
$\osp^{\s}_{N|2m}$ spanned by $F_{11},\dots,F_{m+n,m+n}$. Define
$\epsilon_1,\dots,\epsilon_{m+n}\in\h^*$ by $\epsilon_i(F_{jj})=\delta_{ij}$,
and set $\epsilon_{i'}=-\epsilon_i$ for $i=1,\dots,m+n$, and
$\epsilon_{m+n+1}=0$ if $N=2n+1$. In the case of the standard parity
sequence we also write
\[
 \delta_i=\epsilon_i\quad(1\leqslant i\leqslant m)\qquad\text{and}\qquad
 \varepsilon_j=\epsilon_{m+j}\quad(1\leqslant j\leqslant n).
\]
The isomorphism $\varsigma_\s$ maps $F_{ii}$ to $F_{\sigma(i),\sigma(i)}$.
Identifying the Cartan subalgebras via $\varsigma_\s$, for $1\leqslant i\leqslant m+n$, we find that the
element $\epsilon_i$ associated with $\s$ is $\delta_k$ if $i$ is the
$k$-th index with $\bar\imath=1$, and is $\varepsilon_k$ if $i$ is the
$k$-th index with $\bar\imath=0$.

\begin{lemma}\label{lem:wt}
For $i=1,\dots,m+n$ and all $k,l$ we have
\[
 \big[F_{ii},t_{kl}(u)\big]=(\epsilon_k-\epsilon_l)(F_{ii})\,t_{kl}(u).
\]
Consequently, the coefficients of the series $t_{kl}(u)$ and $e_{kl}(u)$
are weight vectors of weight $\epsilon_k-\epsilon_l$ with respect to the
adjoint action of $\h$, the coefficients of $f_{lk}(u)$ are weight
vectors of weight $\epsilon_l-\epsilon_k$, and the coefficients of
$h_k(u)$ have weight $0$.
\end{lemma}

\begin{proof}
Set $j=i$ in~\eqref{eq:rel0} and take the coefficient of $u^{-1}$.
This gives
\begin{equation*}
 \big[t_{ii}^{(1)},t_{kl}(v)\big]
 =(-1)^{\bar\imath}
  \big(\delta_{ik}-\delta_{il}-\delta_{i'k}+\delta_{i'l}\big)t_{kl}(v).
\end{equation*}
Since $c^{(1)}$ is central and
$\epsilon_k(F_{ii})=\delta_{ik}-\delta_{i'k}$, the first assertion
follows from~\eqref{eq:uemb2}.

Expanding the inverse matrix in~\eqref{eq:qd}, we see that each
monomial in $t^{[s]}_{kl}(v)$ has weight $\epsilon_k-\epsilon_l$,
since the contributions from all intermediate indices cancel.
The asserted weights of the Gauss coefficients now follow
from~\eqref{eq:hef}.
\end{proof}

The simple roots associated with $\s$ are
\begin{equation}\label{eq:sr}
 \alpha_i=\epsilon_i-\epsilon_{i+1},\qquad
 \alpha_{m+n}=
 \begin{cases}
 \epsilon_{m+n}&\text{if }N=2n+1,\\
 2\epsilon_{m+n}&\text{if $N=2n$ and $\overline{m+n}=1$},\\
 \epsilon_{m+n-1}+\epsilon_{m+n}&\text{if $N=2n$ and $\overline{m+n}=0$},
 \end{cases}
\end{equation}
where $i=1,\dots,m+n-1$. By Lemma~\ref{lem:wt}, the series $e_{i,i+1}(u)$ with $1\leqslant i<m+n$
and the first series in~\eqref{eq:sim} have the weights
$\alpha_1,\dots,\alpha_{m+n}$, respectively, while the series
$f_{i+1,i}(u)$ with $1\leqslant i<m+n$ and the second series
in~\eqref{eq:sim} have the weights $-\alpha_1,\dots,-\alpha_{m+n}$. The simple roots are
linearly independent. Denote by $Q_+$ the set of their linear
combinations with coefficients in $\Z_{\gge 0}$, and for
$\beta=c_1\alpha_1+\dots+c_{m+n}\alpha_{m+n}\in Q_+$ set
$\hgt\beta=c_1+\dots+c_{m+n}$.

\subsection{The loop filtration}\label{sec:lf}
Let $z$ be a formal variable and consider the current Lie superalgebra
$\osp_{N|2m}[z]=\osp_{N|2m}\otimes\C[z]$. The filtration on the Yangian
$\Y(\osp_{N|2m})$ defined by
\begin{equation}\label{eq:lf}
 \deg t^{(r)}_{ij}=r-1
\end{equation}
has the property that the associated graded algebra is isomorphic to
the universal enveloping algebra,
\begin{equation}\label{eq:gr}
 \gr\Y(\osp_{N|2m})\cong \rU(\osp_{N|2m}[z]),
\end{equation}
where the image of $t^{(r)}_{ij}$ in the $(r-1)$-th component of
$\gr\Y(\osp_{N|2m})$ corresponds to $(-1)^{\bar\imath}F_{ij}\otimes z^{r-1}$;
see \cite[Prop.~3.29(b) and Remark~3.32]{FT}.

\section{Highest weight representations and odd reflections}\label{sec:hw}

\subsection{Highest weight modules and weight decompositions}\label{sec:hw1}
Fix a parity sequence $\s$. A representation $V$ of the
algebra $\X(\osp^{\s}_{N|2m})$ is called a highest weight representation
if there exists a nonzero vector $\xi\in V$ such that $V$ is generated
by $\xi$,
\begin{equation}\label{eq:hw}
 \begin{aligned}
 t_{ij}(u)\,\xi&=0\qquad\text{for}\quad 1\leqslant i<j\leqslant1',\qquad\text{and}\\
 t_{ii}(u)\,\xi&=\lambda_i(u)\,\xi\qquad\text{for}\quad i=1,\dots,1',
 \end{aligned}
\end{equation}
for some formal series $\lambda_i(u)\in1+u^{-1}\C[\![u^{-1}]\!]$. The vector
$\xi$ is called the highest vector of $V$. The series $\lambda_i(u)$
satisfy the consistency conditions
\[
 \lambda_i(u)\,\lambda_{i'}\big(u-\kappa+(-1)^{\bar1}+\dots+(-1)^{\bar\imath}\big)
 =\lambda_{i+1}(u)\,\lambda_{(i+1)'}\big(u-\kappa+(-1)^{\bar1}+\dots+(-1)^{\bar\imath}\big)
\]
for $i=1,\dots,m+n$ if $N=2n+1$, and for $i=1,\dots,m+n-1$ if $N=2n$;
see \cite[Prop.~3.1]{MR} and \cite[Prop.~3.1]{Mo25}. Consequently, the series
$\lambda_i(u)$ with $i>m+n+1$ are uniquely determined by the first
$m+n+1$ series, and we call the tuple
$\lambda(u)=(\lambda_1(u),\dots,\lambda_{m+n+1}(u))$ the highest weight
of $V$. Given an arbitrary tuple $\lambda(u)$ of such series, the Verma
module $M(\lambda(u))$ is the quotient of $\X(\osp^{\s}_{N|2m})$ by the
left ideal generated by the coefficients of the series $t_{ij}(u)$ with
$1\leqslant i<j\leqslant1'$ and $t_{ii}(u)-\lambda_i(u)$ with
$i=1,\dots,m+n+1$. It is nonzero, and its irreducible quotient is
denoted by $L(\lambda(u))$; see \cite[Sec.~3]{MR} and \cite[Sec.~3]{Mo25}.

% For $i<j$, every term in the expansion of the quasideterminant
% $t^{[i-1]}_{ij}(u)$ is a product with a rightmost factor of the form
% $t_{kj}(u)$ with $k<j$, and every term of $t^{[i-1]}_{ii}(u)-t_{ii}(u)$
% is a product with a rightmost factor of the form $t_{ki}(u)$ with $k<i$.
Let $\xi$ be a vector of an $\X(\osp^{\s}_{N|2m})$-module such that
$t_{ij}(u)\,\xi=0$ for $1\leqslant i<j\leqslant1'$. Using~\eqref{eq:gd2},
the invertibility of the series $h_i(u)$ and induction on $i$, we get
\[
 e_{ij}(u)\,\xi=0\quad\text{for}\quad i<j,\qquad
 h_i(u)\,\xi=t_{ii}(u)\,\xi\quad\text{for}\quad i=1,\dots,1'.
\]
In particular, if moreover $t_{ii}(u)\,\xi=\lambda_i(u)\,\xi$ for all
$i$, then $h_i(u)\,\xi=\lambda_i(u)\,\xi$ for all $i$. Applying this to
the image $\bar1$ of $1$ in $M(\lambda(u))$, we get
$h_i(u)\,\bar1=\lambda_i(u)\,\bar1$ for $i=1,\dots,m+n+1$. By
\cite[Lemmas~4.43, 4.47 and~4.52]{FT}, each series $h_i(u)$ with
$i>m+n+1$ is a product of series of the form $h_a(u+c)^{\pm1}$ with
$a\leqslant m+n+1$ and $c\in\C$. Thus $t_{ii}(u)\,\bar1=h_i(u)\,\bar1$
is a multiple of $\bar1$ for all $i$, so that $\bar1$
satisfies~\eqref{eq:hw}, and $M(\lambda(u))$ and $L(\lambda(u))$ are
highest weight representations. Every
finite-dimensional irreducible representation of
$\X(\osp^{\s}_{N|2m})$ is isomorphic, up to parity shift, to
$L(\lambda(u))$ for some $\lambda(u)$; see \cite[Prop.~3.2]{MR} and \cite[Prop.~3.2]{Mo25}.

Let $V$ be a highest weight representation with the highest vector
$\xi$. By~\eqref{eq:uemb}, the elements $F_{ii}$ act on $\xi$ by
scalars. Denote by $\Lambda\in\h^*$ the corresponding weight and call
it the $\osp$-weight of $\xi$. For $\mu\in\h^*$, let $V_\mu$ be the
weight space of $V$ of weight $\mu$.

\begin{lemma}\label{lem:ws}
Let $V$ be a highest weight representation with the highest vector $\xi$
of $\osp$-weight $\Lambda$. Then
\begin{equation}\label{eq:ws}
 V=\bigoplus_{\beta\in Q_+}V_{\Lambda-\beta}\qquad\text{and}\qquad V_\Lambda=\C\,\xi.
\end{equation}
Moreover, $V$ is spanned by the vectors $y_1\dots y_q\,\xi$ with
$q\geqslant0$, where each $y_a$ is a coefficient of one of the series $f_{i+1,i}(u)$
with $1\leqslant i<m+n$ or of the second series in~\eqref{eq:sim}.
\end{lemma}

\begin{proof}
This follows from a standard argument using
Lemma~\ref{lem:wt}, (G1), and (G2).
\end{proof}

\subsection{Cyclic spans}\label{sec:cs}
Keep the notation of Lemma~\ref{lem:ws}. Let $d\in\h$ be an element such
that $\alpha_i(d)$ is a nonnegative real number for $i=1,\dots,m+n$, and
let $\Pi_d$ be the set of simple roots $\alpha_i$ with $\alpha_i(d)=0$.
Set
\[
 V^+_d=\{v\in V\mid d\,v=\Lambda(d)\,v\}.
\]

\begin{lemma}\label{lem:top}
\begin{enumerate}
\item[\rm(i)] We have $V^+_d=\bigoplus_\beta V_{\Lambda-\beta}$,
summed over the linear combinations $\beta$ of the elements of $\Pi_d$
with coefficients in $\Z_{\gge 0}$. For every weight $\mu$ of $V$, the number
$\Lambda(d)-\mu(d)$ is a nonnegative real number.
\item[\rm(ii)] Let $x\in\X(\osp^{\s}_{N|2m})$ be a weight vector of
weight $\gamma$. If $\gamma(d)$ is a positive real number, then
$x\,V^+_d=0$. If $\gamma(d)=0$, then
$x\,V^+_d\subseteq V^+_d$.
\end{enumerate}
\end{lemma}

\begin{proof}
Part (i) is immediate from~\eqref{eq:ws} and the assumption on $d$. To
prove (ii), take $v\in V_\mu$ with $\mu(d)=\Lambda(d)$. Then
$x\,v\in V_{\mu+\gamma}$ and $(\mu+\gamma)(d)=\Lambda(d)+\gamma(d)$. If
$\gamma(d)>0$, then $x\,v=0$ because $\mu+\gamma$ is not a weight of $V$
by (i). If $\gamma(d)=0$, then $x\,v\in V^+_d$.
\end{proof}

The following proposition is an orthosymplectic analogue of the
restriction result of Chari and Pressley for the Yangians of simple Lie
algebras; see \cite[Lemma~5.2(i),(ii)]{CP96}.

\begin{proposition}\label{prop:cs}
Let $V=L(\lambda(u))$ be the irreducible highest weight representation
of $\X(\osp^{\s}_{N|2m})$ with the highest vector $\xi$, and let $d$ be
as above.
\begin{enumerate}
\item[\rm(a)] Suppose that $\Pi_d=\{\alpha_{s+1},\dots,\alpha_{m+n}\}$,
where $0\leqslant s\leqslant m+n-1$ if $N=2n+1$, and
$0\leqslant s\leqslant m+n-2$ if $N=2n$. Let $\mathcal L$ be the image
of the extended Yangian
$\X(\osp^{\s_{s+1}\dots\s_{m+n}}_{N^\circ|2m^\circ})$ under the
embedding~\eqref{eq:embs}. Then $V^+_d=\mathcal L\,\xi$, and
this is the irreducible highest weight $\mathcal L$-module with the
highest vector $\xi$ and the highest weight
$(\lambda_{s+1}(u),\dots,\lambda_{m+n+1}(u))$.
\item[\rm(b)] Suppose that $\Pi_d=\{\alpha_p,\dots,\alpha_{q-1}\}$, where
$1\leqslant p<q\leqslant m+n$. Let $\mathcal L$ be the image of
$\Y(\gl^{\s_p\dots\s_q})$ under the homomorphism~\eqref{eq:glemb}. Then
$V^+_d=\mathcal L\,\xi$, and this is the irreducible highest
weight $\Y(\gl^{\s_p\dots\s_q})$-module with the highest vector $\xi$
and the highest weight $(\lambda_p(u),\dots,\lambda_q(u))$.
\end{enumerate}
\end{proposition}

\begin{proof}
We first show that $\mathcal L$ preserves $V^+_d$ and that $\xi$ is a
highest vector for $\mathcal L$ with the asserted highest weight.

Consider
case~(a) first. By Corollary~\ref{cor:emb}, the
embedding~\eqref{eq:embs} maps the series $h_i(u)$, $e_{ij}(u)$ and
$f_{ji}(u)$ of the first algebra, where $s+1\leqslant i\leqslant(s+1)'$
and $i<j\leqslant(s+1)'$, to the series of $\X(\osp^{\s}_{N|2m})$
denoted by the same symbols. Applying~\eqref{eq:gd2} to the first
algebra, we find that the coefficients of these series generate
$\mathcal L$. By Lemma~\ref{lem:wt}, their weights have the form
$\epsilon_i-\epsilon_j$ with $s+1\leqslant i,j\leqslant(s+1)'$. Since the roots
$\alpha_{s+1},\dots,\alpha_{m+n}$ vanish at $d$, \eqref{eq:sr}
gives $\epsilon_i(d)=0$ for $s+1\leqslant i\leqslant m+n$; here we use
the condition $s\leqslant m+n-2$ if $N=2n$. It follows that $\epsilon_i(d)=0$ for
$s+1\leqslant i\leqslant(s+1)'$, and $\mathcal L$ preserves
$V^+_d$ by Lemma~\ref{lem:top}(ii). Moreover, $e_{ij}(u)\,\xi=0$
for $i<j$ and $h_i(u)\,\xi=\lambda_i(u)\,\xi$ for all $i$; see Section~\ref{sec:hw1}. Using~\eqref{eq:gd2} for the first algebra once
again, we conclude that $\xi$ is a highest vector for $\mathcal L$ with
the highest weight $(\lambda_{s+1}(u),\dots,\lambda_{m+n+1}(u))$. Note also that the coefficients of the series $e_{i,i+1}(u)$ and
$f_{i+1,i}(u)$ with $s<i<m+n$, and of the two series in~\eqref{eq:sim},
belong to $\mathcal L$.

Now consider case~(b). The roots $\alpha_p,\dots,\alpha_{q-1}$ vanish at
$d$, and so $\epsilon_p(d)=\dots=\epsilon_q(d)$. By Lemmas~\ref{lem:wt}
and~\ref{lem:top}(ii), the coefficients of the series $t_{kl}(u)$,
$h_k(u)$, $e_{kl}(u)$ and $f_{lk}(u)$ with $p\leqslant k,l\leqslant q$
preserve $V^+_d$; in particular, so does $\mathcal L$. Suppose
that $p>1$, and let $a<p\leqslant l\leqslant q$. The root
$\alpha_{p-1}$ does not belong to $\Pi_d$, which gives
\begin{equation*}
 (\epsilon_a-\epsilon_l)(d)=\sum_{i=a}^{l-1}\alpha_i(d)\geqslant\alpha_{p-1}(d)>0.
\end{equation*}
By Lemma~\ref{lem:top}(ii), the coefficients of $e_{al}(u)$ annihilate
$V^+_d$. Therefore~\eqref{eq:gd2} gives
\begin{equation*}
 t_{kl}(u)\,w=\sum_{a=p}^{\min(k,l)}f_{ka}(u)\,h_a(u)\,e_{al}(u)\,w
 \qquad\text{for}\quad p\leqslant k,l\leqslant q,\quad w\in V^+_d,
\end{equation*}
and this relation obviously holds for $p=1$ as well. In other words, on
$V^+_d$ the matrix $[t_{kl}(u)]_{k,l=p}^q$ is the product of the
submatrices of $F(u)$, $H(u)$ and $E(u)$ formed by the rows and columns
with the indices $p,\dots,q$. On the other hand, let $\bar h_k(u)$,
$\bar e_{kl}(u)$ and $\bar f_{lk}(u)$ be the series defined by the Gauss
decomposition of the matrix $[\bar t_{kl}(u)]_{k,l=p}^q$ over
$\Y(\gl^{\s_p\dots\s_q})$, as in~\eqref{eq:gd}. Its image in
$\End(V^+_d)[\![u^{-1}]\!]$ is another factorization of the same
form. By the uniqueness of the Gauss decomposition, the series
$\bar h_k(u)$, $\bar e_{kl}(u)$ and $\bar f_{lk}(u)$ act on
$V^+_d$ as $h_k(u)$, $e_{kl}(u)$ and $f_{lk}(u)$, respectively.
In particular, the coefficients of the series $e_{i,i+1}(u)$ and
$f_{i+1,i}(u)$ with $p\leqslant i<q$ act on $V^+_d$ as elements
of $\mathcal L$. Finally, by~\eqref{eq:hw} and~\eqref{eq:glemb}, $\xi$ is
a highest vector for $\Y(\gl^{\s_p\dots\s_q})$ with the highest weight
$(\lambda_p(u),\dots,\lambda_q(u))$.

Next we verify that $V^+_d=\mathcal L\,\xi$. By Lemma~\ref{lem:ws},
the space $V$ is spanned by the vectors $y_1\dots y_k\,\xi$, where each
$y_a$ is a coefficient of one of the series $f_{i+1,i}(u)$ with
$1\leqslant i<m+n$ or of the second series in~\eqref{eq:sim}. These series have the weights
$-\alpha_1,\dots,-\alpha_{m+n}$; let $-\alpha_{i_a}$ be the weight of
$y_a$. The values $\alpha_i(d)$ are nonnegative, so the weight
$\Lambda-\alpha_{i_1}-\dots-\alpha_{i_k}$ takes the value $\Lambda(d)$
at $d$ if and only if $\alpha_{i_1},\dots,\alpha_{i_k}\in\Pi_d$. As $V$
is the direct sum of its weight spaces, the vectors
$y_1\dots y_k\,\xi$ with this property span $V^+_d$. For each of
them, all the vectors $y_c\dots y_k\,\xi$ belong to $V^+_d$, and
as shown above every $y_a$ acts on $V^+_d$ as an element of
$\mathcal L$. Therefore $y_1\dots y_k\,\xi\in\mathcal L\,\xi$. This proves
that $V^+_d\subseteq\mathcal L\,\xi$, and the reverse inclusion
holds because $\mathcal L$ preserves $V^+_d$.

It remains to prove that $V^+_d$ is irreducible. We first show that every
vector of $V$ annihilated by the coefficients of all series
$e_{i,i+1}(u)$ with $1\leqslant i<m+n$ and of the first series
in~\eqref{eq:sim} is a multiple of $\xi$. As these coefficients are weight vectors, they
annihilate each weight component of such a vector. Let $v$ be a
nonzero weight component, of weight $\mu$. By (G1) and (G2) we have
$\X(\osp^{\s}_{N|2m})\,v=\X^{<}\X^{0}\,v$. The coefficients of the
series $h_k(u)$ have weight $0$, and by (G1) the subalgebra $\X^{<}$ is
generated by elements whose weights lie in $-Q_+$. The representation
$V$ is irreducible, which implies that all its weights lie in
$\mu-Q_+$. In particular, $\Lambda\in\mu-Q_+$. Together with
$\mu\in\Lambda-Q_+$, this gives $\mu=\Lambda$, and the claim follows
from~\eqref{eq:ws}.

Now let $W$ be a nonzero $\mathcal L$-submodule of $V^+_d$. The
coefficients of the series $e_{i,i+1}(u)$ with $1\leqslant i<m+n$ and of
the first series in~\eqref{eq:sim} preserve $W$. Indeed, those whose weights
belong to $\Pi_d$ act on $V^+_d$ as elements of $\mathcal L$ as established above, while the coefficients of weight $\alpha_i\notin\Pi_d$
annihilate $V^+_d$ by Lemma~\ref{lem:top}(ii), as
$\alpha_i(d)>0$. Each of these coefficients raises the weight by a
simple root, so a product of $k$ of them maps $V_\mu$ to
$V_{\mu+\beta}$ with $\beta\in Q_+$ and $\hgt\beta=k$, and
$V_{\mu+\beta}=0$ if $k>\hgt(\Lambda-\mu)$ by~\eqref{eq:ws}. Take a
nonzero vector $w\in W$. Because it has finitely many weight components,
we can choose a product of such coefficients of maximal length which
does not annihilate $w$, the empty product being allowed. Applying this
product to $w$, we get a nonzero vector of $W$ annihilated by the
coefficients of all these series. This
vector is a multiple of $\xi$, and therefore $\xi\in W$. Since $V^+_d=\mathcal L\,\xi$, we obtain $W=V^+_d$.

Thus $V^+_d$ is an irreducible $\mathcal L$-module generated by
its highest vector $\xi$, which proves both parts of the proposition.
\end{proof}

\subsection{Odd reflections}\label{sec:or}

We recall the rank-one odd reflection for the change of parity sequence
from $10$ to $01$. The finite-dimensionality criterion follows from
\cite[Thm.~4(1)]{Z95}, and the formulas for the reflected highest
vector are the rank-one case of \cite[Cor.~4.6 and the paragraph
following its proof]{Mo22}, written in the original RTT generators;
see also \cite[Thm.~4.3]{Lu22} and the proof of \cite[Prop.~3.3]{Mo25},
where the parity sequence $10$ is used.

\begin{lemma}\label{lem:gl11}
Let $\alpha(u)$ and $\beta(u)$ be formal series such that
$\alpha(u)/\beta(u)$ is a rational function in $u^{-1}$, and let
$\overline L$ be the irreducible highest weight representation of
$\Y(\gl_{1|1})$ with the highest vector $\bar\xi$ and the highest weight
$(\alpha(u),\beta(u))$. Then $\overline L$ is finite-dimensional, and it
contains a nonzero vector $\bar\zeta$ such that
\begin{equation}\label{eq:gl11}
 \bar t_{21}(u)\,\bar\zeta=0,\qquad
 \bar t_{11}(u)\,\bar\zeta=\alpha^{[1]}(u)\,\bar\zeta,\qquad
 \bar t_{22}(u)\,\bar\zeta=\beta^{[1]}(u)\,\bar\zeta.
\end{equation}
\end{lemma}

For $j=0,1,\dots,n$ consider the parity sequence
\begin{equation}\label{eq:sj}
 \s^{(j)}=1\dots1\,0\dots0\,1\,0\dots0
\end{equation}
with $m-1$ ones at the beginning, followed by $j$ zeros, one more $1$,
and $n-j$ zeros; thus $\s^{(0)}=\s^{\rm st}$. By the description in
Section~\ref{sec:wt}, the elements $\epsilon_1,\dots,\epsilon_{m+n}$
associated with $\s^{(j)}$ are
\begin{equation}\label{eq:ord}
 \delta_1,\dots,\delta_{m-1},\varepsilon_1,\dots,\varepsilon_j,\delta_m,
 \varepsilon_{j+1},\dots,\varepsilon_n,
\end{equation}
respectively. The following proposition is contained in the arguments
of \cite[Sec.~3.1]{MR} and in the proof of \cite[Thm.~3.7]{Mo25}, where
the representation $L(\lambda(u))$ is assumed to be finite-dimensional.
Since we will use it before the finite-dimensionality is known, we give
a self-contained proof.

\begin{proposition}\label{prop:or}
Let $L(\lambda(u))$ be the irreducible highest weight representation of
$\X(\osp_{N|2m})$ associated with the standard parity sequence. Let
$1\leqslant j_0\leqslant n$ if $N=2n+1$, and $1\leqslant j_0\leqslant n-1$
if $N=2n$. Suppose that the ratios $\lambda_m(u)/\lambda_{m+j}(u)$ are
rational functions in $u^{-1}$ for $j=1,\dots,j_0$. Then the first $j_0$
steps of~\eqref{eq:ch} are defined, and for each $j=0,1,\dots,j_0$ the
$\X(\osp^{\s^{(j)}}_{N|2m})$-module $L(\lambda(u))^{\s^{(j)}}$ is a
highest weight module with the highest weight
\begin{equation}\label{eq:orw}
 \big(\lambda_1(u),\dots,\lambda_{m-1}(u),\lambda^{[1]}_{m+1}(u),\dots,\lambda^{[1]}_{m+j}(u),
 \lambda^{[j]}_m(u),\lambda_{m+j+1}(u),\dots,\lambda_{m+n+1}(u)\big).
\end{equation}
\end{proposition}

\begin{proof}
We use induction on $j$, the case $j=0$ being trivial. Write
$V=L(\lambda(u))$ and suppose that $V^{\s^{(j-1)}}$ is a highest weight
module with a highest vector $\xi'$ and the highest weight
$\mu(u)=(\mu_1(u),\dots,\mu_{m+n+1}(u))$ given by~\eqref{eq:orw} with
$j$ replaced by $j-1$. By~\eqref{eq:or1}, each preceding reflection
multiplies $\lambda_m(u)$ by a rational factor, which shows that the
ratio $\lambda^{[j-1]}_m(u)/\lambda_{m+j}(u)$ is rational.

Let $\alpha_1,\dots,\alpha_{m+n}$ be the simple roots associated with
$\s^{(j-1)}$. By~\eqref{eq:ord}, we have
$\alpha_{m+j-1}=\delta_m-\varepsilon_j$. Choose $d\in\h$ such that
$\alpha_{m+j-1}(d)=0$, $\alpha_{m+n}(d)=3$ if $N=2n$, and
$\alpha_i(d)=1$ for all other $i\in\{1,\dots,m+n\}$. Note that
$m+j\leqslant m+n$ if $N=2n+1$, while $m+j\leqslant m+n-1$ and
$\overline{m+n}=0$ if $N=2n$. Hence $\epsilon_{m+n}(d)=1$ in both cases,
and
\[
 \epsilon_1(d)>\dots>\epsilon_{m+j-1}(d)=\epsilon_{m+j}(d)
 >\dots>\epsilon_{m+n}(d)=1,
\]
while $\epsilon_{i'}(d)=-\epsilon_i(d)$ for $i\leqslant m+n$, and
$\epsilon_{m+n+1}(d)=0$ if $N=2n+1$. In particular,
$(\epsilon_k-\epsilon_l)(d)>0$ whenever $1\leqslant k<l\leqslant1'$ and
$(k,l)$ is different from $(m+j-1,m+j)$ and $((m+j)',(m+j-1)')$.

By Proposition~\ref{prop:cs}(b) with $p=m+j-1$ and $q=m+j$, the space
$V^+_d=\Y(\gl_{1|1})\,\xi'$ is the irreducible highest weight
$\Y(\gl_{1|1})$-module with the highest weight
$(\lambda^{[j-1]}_m(u),\lambda_{m+j}(u))$. By Lemma~\ref{lem:gl11}, this
space contains a nonzero vector $\zeta'$ such that
\[
 t_{m+j,m+j-1}(u)\,\zeta'=0,\qquad
 t_{m+j-1,m+j-1}(u)\,\zeta'=\lambda^{[j]}_m(u)\,\zeta',\qquad
 t_{m+j,m+j}(u)\,\zeta'=\lambda^{[1]}_{m+j}(u)\,\zeta',
\]
where the generators are those of $\X(\osp^{\s^{(j-1)}}_{N|2m})$. By
Lemma~\ref{lem:wt}, the coefficients of $t_{m+j,m+j-1}(u)$ have the same
weight, and those of $t_{m+j-1,m+j-1}(u)$ and $t_{m+j,m+j}(u)$ have
weight $0$. Hence these relations hold for each weight component of
$\zeta'$, and replacing $\zeta'$ by one of its nonzero weight components,
we may assume that $\zeta'$ is a weight vector. By
Lemma~\ref{lem:top}(ii), we have $t_{kl}(u)\,\zeta'=0$ for all
$1\leqslant k<l\leqslant1'$ except $(k,l)=(m+j-1,m+j)$ and
$(k,l)=((m+j)',(m+j-1)')$. Moreover,
$V^+_d=\Y(\gl_{1|1})\,\zeta'$ as $V^+_d$ is irreducible.
The vector $\zeta'$ is annihilated by the coefficients of
$t_{m+j,m+j-1}(u)$ and is an eigenvector of $t_{m+j-1,m+j-1}(u)$ and
$t_{m+j,m+j}(u)$. Therefore, by the PBW theorem
for $\Y(\gl_{1|1})$, with the coefficients of $\bar t_{12}(u)$ placed
first and those of $\bar t_{21}(u)$ last, the space $V^+_d$ is
spanned by the products of coefficients of $t_{m+j-1,m+j}(u)$ applied
to $\zeta'$. So every weight of $V^+_d$ lies in
$\wt(\zeta')+\Z_{\gge 0}\alpha_{m+j-1}$. The series
$t_{(m+j-1)',(m+j)'}(u)$ has weight $-\alpha_{m+j-1}$, and
Lemma~\ref{lem:top}(ii) gives
$t_{(m+j-1)',(m+j)'}(u)\,\zeta'\in V^+_d$. This vector must
vanish because $\wt(\zeta')-\alpha_{m+j-1}$ is not a weight of
$V^+_d$.

Now let $k\in\{1,\dots,m+n+1\}$ be different from $m+j-1$ and $m+j$. As
$(m+j)'\geqslant m+n+2$, we have $k\neq(m+j-1)',(m+j)'$, and
\eqref{eq:rel} applies to $[t_{kk}(u),t_{ab}(v)]$ for
$a,b\in\{m+j-1,m+j\}$. If $k<m+j-1$, then
$(\epsilon_k-\epsilon_b)(d)>0$, and so $t_{kb}(v)\,V^+_d=0$ by
Lemma~\ref{lem:top}(ii). Hence~\eqref{eq:rel} implies
$[t_{kk}(u),t_{ab}(v)]\,V^+_d=0$, because the multiplication by
$u-v$ is injective on $V[\![u^{-1},v^{-1}]\!]$. If $k>m+j$, we get the same
conclusion by applying~\eqref{eq:rel} to $[t_{ab}(v),t_{kk}(u)]$ and
using $t_{ak}(u)\,V^+_d=0$. Thus $t_{kk}(u)$ commutes on
$V^+_d$ with the action of $\Y(\gl_{1|1})$. Since
$V^+_d=\Y(\gl_{1|1})\,\xi'$ and
$t_{kk}(u)\,\xi'=\mu_k(u)\,\xi'$, the series $t_{kk}(u)$ acts on
$V^+_d$ as the multiplication by $\mu_k(u)$; in particular,
$t_{kk}(u)\,\zeta'=\mu_k(u)\,\zeta'$.

By~\eqref{eq:vs}, the isomorphism
$\varsigma_{\s^{(j-1)}}^{-1}\circ\varsigma_{\s^{(j)}}:
\X(\osp^{\s^{(j)}}_{N|2m})\to\X(\osp^{\s^{(j-1)}}_{N|2m})$ interchanges
the indices $m+j-1$ and $m+j$, as well as $(m+j-1)'$ and $(m+j)'$, and
fixes all other indices. Therefore, in $V^{\s^{(j)}}$, the vector
$\zeta'$ is annihilated by all series $t_{kl}(u)$ with $k<l$ and is an
eigenvector of $t_{kk}(u)$ for $k=1,\dots,m+n+1$, with the eigenvalues
given by~\eqref{eq:orw}. This yields a nonzero homomorphism from the
corresponding Verma module of $\X(\osp^{\s^{(j)}}_{N|2m})$ to the
irreducible module $V^{\s^{(j)}}$, which is necessarily surjective. Thus
$V^{\s^{(j)}}$ is a quotient of this Verma module, and so it is a
highest weight module with the highest weight~\eqref{eq:orw}; see
Section~\ref{sec:hw1}.
\end{proof}

\section{A finite-dimensionality criterion}\label{sec:fd}

\subsection{Local nilpotency}\label{sec:nil}
We will need the following two lemmas.

\begin{lemma}\label{lem:prop}
Let $\mathcal A$ be an associative superalgebra, and let $y\in\mathcal A$
be an even element such that the operator $\ad y$ is locally nilpotent
on $\mathcal A$. Suppose that $y^k\,v=0$ for a vector $v$ of an
$\mathcal A$-module and some $k\geqslant1$. Then $y$ acts locally
nilpotently on the cyclic span $\mathcal A\,v$.
\end{lemma}

\begin{proof}
It follows from the identity
\[
 y^r\,x\,v=\sum_{a=0}^{r}\binom ra(\ad y)^a(x)\,y^{r-a}\,v.\qedhere
\]
\end{proof}

\begin{lemma}\label{lem:adn}
Let $1\leqslant j\leqslant m+n$ and $\bar \jmath=1$. Then the operator
$(\ad t^{(1)}_{j'j})^3$ annihilates all generators $t^{(r)}_{kl}$ of
$\X(\osp^{\s}_{N|2m})$. Consequently, $\ad t^{(1)}_{j'j}$ is locally
nilpotent on $\X(\osp^{\s}_{N|2m})$.
\end{lemma}

\begin{proof}
Taking the coefficient of $u^{-1}$ in~\eqref{eq:rel0} with $(i,j)$ replaced by $(j',j)$ and using $\bar \jmath=1$ and $\theta_{j'}=-\theta_j$, we get $\big[t^{(1)}_{j'j},t_{kl}(v)\big]
 =2\delta_{l,j'}\,t_{kj}(v)-2\delta_{k,j}\,t_{j'l}(v)$.
Applying the same identity again gives
\begin{equation*}
 (\ad t^{(1)}_{j'j})^2\,t_{kl}(v)
 =-8\delta_{k,j}\delta_{l,j'}\,t_{j'j}(v).
\end{equation*}
Since $\big[t^{(1)}_{j'j},t_{j'j}(v)\big]=0$, taking coefficients of
$v^{-r}$ yields $(\ad t^{(1)}_{j'j})^3\,t^{(r)}_{kl}=0$. Note that $\ad t^{(1)}_{j'j}$ is an even derivation. By the Leibniz
rule, its $(2q+1)$-st power annihilates every product of $q$ generators,
since in each term at least one factor is differentiated three or more
times, proving the local nilpotence.
\end{proof}

\subsection{The criterion}\label{sec:crit}
Consider the standard parity sequence. The even part of $\osp_{N|2m}$ is
isomorphic to the semisimple Lie algebra $\so_N\oplus\sp_{2m}$, and
$\h$ is its Cartan subalgebra. The positive roots of $\so_N\oplus\sp_{2m}$ are taken to be the even
roots of $\osp_{N|2m}$ belonging to $Q_+$. The corresponding simple roots of $\so_N\oplus\sp_{2m}$ are
\begin{equation}\label{eq:evs}
\begin{split}
 &\delta_i-\delta_{i+1}\ (1\leqslant i<m),\qquad 2\delta_m,\\
 &\varepsilon_j-\varepsilon_{j+1}\ (1\leqslant j<n),\qquad 
 \begin{cases}\varepsilon_n&\text{if }N=2n+1,\\
 \varepsilon_{n-1}+\varepsilon_n&\text{if }N=2n.\end{cases}    
\end{split}
\end{equation}

\begin{proposition}\label{prop:int}
Let $L(\lambda(u))$ be the irreducible highest weight representation of
$\X(\osp_{N|2m})$ with the highest vector $\xi$. Suppose that each of the
elements
\begin{equation}\label{eq:list}
\begin{split}
 &t^{(1)}_{i+1,i}\ (1\leqslant i<m),\qquad t^{(1)}_{m'm},\\
 &t^{(1)}_{m+j+1,m+j}\ (1\leqslant j<n),\qquad
 \begin{cases}t^{(1)}_{m+n+1,m+n}&\text{if }N=2n+1,\\
 t^{(1)}_{m+n+1,m+n-1}&\text{if }N=2n,\end{cases}
\end{split}
\end{equation}
acts nilpotently on $\xi$. Then $L(\lambda(u))$ is finite-dimensional.
\end{proposition}

\begin{proof}
Write $V=L(\lambda(u))$ and let $\Lambda$ be the $\osp$-weight of
$\xi$. For each positive root $\alpha$ of $\so_N\oplus\sp_{2m}$ choose
root vectors $e_\alpha$ and $f_\alpha$ of weights $\alpha$ and
$-\alpha$, respectively, such that $h_\alpha=[e_\alpha,f_\alpha]$
satisfies $\alpha(h_\alpha)=2$. By~\eqref{eq:uemb2} and
Lemma~\ref{lem:wt}, the elements~\eqref{eq:list} are nonzero multiples
of the elements $f_\alpha$, where $\alpha$ runs over the simple roots
\eqref{eq:evs} in the same order. Each $e_\alpha$ is a multiple of an
element $F_{kl}$ with $k<l$, and so $e_\alpha\,\xi=0$ by~\eqref{eq:hw}.

We first observe that $\Lambda(h_\alpha)\in\Z_{\gge 0}$ and
$f_\alpha^{\Lambda(h_\alpha)+1}\,\xi=0$ for every simple root $\alpha$
of $\so_N\oplus\sp_{2m}$. For $q\geqslant1$, we have
$e_\alpha\,f_\alpha^q\,\xi=q\big(\Lambda(h_\alpha)-q+1\big)\,f_\alpha^{q-1}\,\xi$.
Since $f_\alpha$ acts nilpotently on $\xi$, there exists a minimal $q\geqslant1$ with $f_\alpha^q\,\xi=0$. Then
$q\big(\Lambda(h_\alpha)-q+1\big)\,f_\alpha^{q-1}\,\xi=0$ and
$f_\alpha^{q-1}\,\xi\neq0$, which gives $\Lambda(h_\alpha)=q-1$.

We next show that the space $\rU(\so_N\oplus\sp_{2m})\,\xi$ is
finite-dimensional. Let $\alpha$ be a simple root of
$\so_N\oplus\sp_{2m}$. The operator $\ad f_\alpha$ is nilpotent on
$\so_N\oplus\sp_{2m}$, hence locally nilpotent on
$\rU(\so_N\oplus\sp_{2m})$, and Lemma~\ref{lem:prop} shows that $f_\alpha$
acts locally nilpotently on $\rU(\so_N\oplus\sp_{2m})\,\xi$. The weights
of this space are of the form $\Lambda$ minus a linear combination of
the positive roots of $\so_N\oplus\sp_{2m}$ with coefficients in $\Z_{\gge 0}$,
which implies that $e_\alpha$ also acts locally nilpotently on it.
Therefore the set of weights of $\rU(\so_N\oplus\sp_{2m})\,\xi$ is
invariant under the Weyl group of $\so_N\oplus\sp_{2m}$; see
\cite[Sec.~21.2]{H}. Every orbit of the Weyl group contains a dominant
weight, which is then a weight of $\rU(\so_N\oplus\sp_{2m})\,\xi$ lying
below $\Lambda$. As shown above, $\Lambda$ is dominant integral, and only
finitely many dominant weights lie below $\Lambda$; see
\cite[Sec.~13.2]{H}. Hence $\rU(\so_N\oplus\sp_{2m})\,\xi$ has finitely
many weights. Its weight spaces are finite-dimensional because it is a
highest weight module over $\so_N\oplus\sp_{2m}$, and the claim
follows.

It follows that $\rU(\osp_{N|2m})\,\xi$ is finite-dimensional as well.
Indeed, by the PBW theorem, $\rU(\osp_{N|2m})$ is spanned by the
products $z_1\dots z_q\,x$, where $x\in\rU(\so_N\oplus\sp_{2m})$ and
$z_1,\dots,z_q$ are distinct elements of a fixed basis of the odd part
of $\osp_{N|2m}$, taken in a fixed order. Consider the
distinguished triangular decomposition
$\osp_{N|2m}=\mathfrak n^-\oplus\h\oplus\mathfrak n^+$ determined by
the standard parity sequence, where $\mathfrak n^+$ is spanned by the
elements $F_{kl}$ with $k<l$ (note that $F_{kk'}=0$ if $\bar k=0$). By
\eqref{eq:uemb2} and~\eqref{eq:hw}, we have $\mathfrak n^+\,\xi=0$.
Hence $\rU(\osp_{N|2m})\,\xi$ is a finite-dimensional highest weight
module over $\osp_{N|2m}$ of highest weight $\Lambda$, and its
irreducible quotient is finite-dimensional. In particular, $\Lambda$
belongs to the set $X^+$ of~\cite[(2.2)]{BCM}.

We now reduce to the Yangian $\Y(\osp_{N|2m})$. The coefficients of $c(u)$ are
central and preserve the line $V_\Lambda=\C\,\xi$, so they act on $V$ as
the multiplications by scalars. Let $c_V(u)$ be the corresponding
series. There is a unique series $f(u)=1+f^{(1)}u^{-1}+\cdots\in1+u^{-1}\C[\![u^{-1}]\!]$ such that
$f(u-\kappa)f(u)\,c_V(u)=1$. Compose
the action of $\X(\osp_{N|2m})$ on $V$ with the
automorphism~\eqref{eq:aut} associated with $f(u)$. In the resulting
module, $c(u)$ acts as $1$, and therefore it is a module over the Yangian
$\Y(\osp_{N|2m})$. Under this automorphism, $t^{(1)}_{ii}$ is replaced by
$t^{(1)}_{ii}+f^{(1)}$ and $c^{(1)}$ by $c^{(1)}+2f^{(1)}$, while the
generators $t^{(1)}_{ij}$ with $i\neq j$ are unchanged. By
\eqref{eq:uemb2}, the action of $\osp_{N|2m}$ on $V$ does not change.
The vector $\xi$ is a highest vector of the new module, with the
highest weight $(f(u)\lambda_1(u),\dots,f(u)\lambda_{m+n+1}(u))$. From now
on, we regard $V$ as a $\Y(\osp_{N|2m})$-module in this way.

Finally, let $\Y(\osp_{N|2m})_q$ be the subspace of
$\Y(\osp_{N|2m})$ spanned by the elements of degree at most $q$ with
respect to~\eqref{eq:lf}. Set $V_{(q)}=\Y(\osp_{N|2m})_q\,\xi$ for
$q\geqslant0$ and $V_{(-1)}=0$. This defines an exhaustive filtration of
$V$, and by~\eqref{eq:gr} the associated graded space
$\gr V=\bigoplus_{q\geqslant0}V_{(q)}/V_{(q-1)}$ is a cyclic
$\osp_{N|2m}[z]$-module generated by the image $\bar\xi$ of $\xi$. The
element $F_{ij}\otimes z^{r-1}$ acts on $\gr V$ as the image of
$(-1)^{\bar\imath}t^{(r)}_{ij}$. We claim that
\begin{align}
 (F_{kl}\otimes z^q)\,\bar\xi&=0
   &&\text{for}\quad k<l,\ q\geqslant0,\label{eq:w1}\\
 (h\otimes z^q)\,\bar\xi&=\delta_{q0}\,\Lambda(h)\,\bar\xi
   &&\text{for}\quad h\in\h,\ q\geqslant0,\label{eq:w2}\\
 (f_\alpha\otimes1)^{\Lambda(h_\alpha)+1}\,\bar\xi&=0
   &&\text{for every simple root $\alpha$ of $\so_N\oplus\sp_{2m}$}.\label{eq:w3}
\end{align}
Relation~\eqref{eq:w1} holds because $t^{(q+1)}_{kl}\,\xi=0$. For
\eqref{eq:w2} with $q=0$, use $h\,\xi=\Lambda(h)\,\xi$. For $q>0$ it
suffices to take $h=F_{kk}$ with $k\leqslant m+n$. Then $t^{(q+1)}_{kk}\,\xi$
is a multiple of $\xi$, so it belongs to $V_{(0)}\subseteq V_{(q-1)}$,
and its image in $V_{(q)}/V_{(q-1)}$ is zero. Note
that $V_{(0)}=\rU(\osp_{N|2m})\,\xi$, and that $\osp_{N|2m}\otimes1$ acts
on the component $V_{(0)}$ of $\gr V$ as $\osp_{N|2m}$ acts on
$\rU(\osp_{N|2m})\,\xi$. Then \eqref{eq:w3} follows from the first part of the proof.

Define $\psi_\Lambda\in(\h\otimes\C[z])^*$ by
$\psi_\Lambda(h\otimes g(z))=\Lambda(h)\,g(0)$, which vanishes on $\h\otimes z\C[z]$. Then
$\psi_\Lambda|_{\h}=\Lambda\in X^+$. By \eqref{eq:w1}--\eqref{eq:w3} and the description of $\mathfrak n^+$ above, the vector $\bar\xi$ satisfies the defining
relations of the local Weyl module $W^{\rm loc}_{\C[z]}(\psi_\Lambda)$ of
\cite[Def.~8.1]{BCM}, associated with the distinguished triangular
decomposition of $\osp_{N|2m}$. Note that in \cite[Def.~8.1]{BCM} the
relations involving powers of the negative root vectors are imposed only
for the simple roots of the subalgebra $\mathfrak r$ of
\cite[(2.1)]{BCM}, which is the even part $\so_N\oplus\sp_{2m}$ of
$\osp_{N|2m}$. Therefore there is
a surjective homomorphism of $\osp_{N|2m}[z]$-modules
$W^{\rm loc}_{\C[z]}(\psi_\Lambda)\to\gr V$ which takes the generator to
$\bar\xi$. The Lie superalgebra $\osp_{N|2m}$ is simple and basic
classical of type~II, that is, its odd part is an irreducible module
over its even part. The algebra $\C[z]$ is finitely generated and
infinite-dimensional. By \cite[Thm.~8.13(a)]{BCM}, the local Weyl module
$W^{\rm loc}_{\C[z]}(\psi_\Lambda)$ is finite-dimensional, and hence so is
$\gr V$. Then $V_{(q)}=V_{(q-1)}$ for all sufficiently large $q$. The
filtration is exhaustive, and so $\dim V=\dim\gr V<\infty$.
\end{proof}

\subsection{Two consequences}\label{sec:cons}
Now we deduce the nilpotency of some simple root vectors using Proposition~\ref{prop:cs}, assuming certain conditions for the highest weight.
\begin{lemma}\label{lem:sp}
Let $L(\lambda(u))$ be the irreducible highest weight representation of
$\X(\osp_{N|2m})$ with the highest vector $\xi$. Suppose that there exist
monic polynomials $P_1(u),\dots,P_{m-1}(u)$ in $u$ such that
\begin{equation}\label{eq:sp}
 \frac{\lambda_{i+1}(u)}{\lambda_i(u)}=\frac{P_i(u+1)}{P_i(u)}
 \qquad\text{for}\quad i=1,\dots,m-1.
\end{equation}
Then the elements $t^{(1)}_{i+1,i}$ with $i=1,\dots,m-1$ act nilpotently
on $\xi$.
\end{lemma}

\begin{proof}
Write $V=L(\lambda(u))$ and fix $i\in\{1,\dots,m-1\}$. Choose $d\in\h$
by
\[
 \delta_a(d)=
 \begin{cases}m+n-a,&1\leqslant a\leqslant i,\\ m+n-a+1,&i<a\leqslant m,\end{cases}
 \qquad
 \varepsilon_b(d)=n-b+1,\quad 1\leqslant b\leqslant n.
\]
Then $\alpha_i(d)=\delta_i(d)-\delta_{i+1}(d)=0$, the last simple root
takes the value $3$ at $d$ if $N=2n$, and all other simple roots take
the value $1$. Thus $\Pi_d=\{\alpha_i\}$. By Proposition~\ref{prop:cs}(b)
with $p=i$ and $q=i+1$, the cyclic span $\Y(\gl_{0|2})\,\xi$ is the
irreducible highest weight $\Y(\gl_{0|2})$-module with the highest weight
$(\lambda_i(u),\lambda_{i+1}(u))$, where $\Y(\gl_{0|2})$ acts via
\eqref{eq:glemb} with $p=i$ and $q=i+1$.

 As the indices $i$ and $i+1$ are odd, the sign in~\eqref{eq:glrel}
 equals $-1$ for all generators of $\Y(\gl_{0|2})$, and all these
 generators are even. Replacing $u$ and $v$ by $-u$ and $-v$, we find
 that the series $\bar t_{kl}(-u)$, $k,l\in\{i,i+1\}$, satisfy
 \[
  \big[\bar t_{kl}(-u),\bar t_{ab}(-v)\big]=\frac{1}{u-v}
  \big(\bar t_{al}(-u)\,\bar t_{kb}(-v)-\bar t_{al}(-v)\,\bar t_{kb}(-u)\big),
 \]
 which are the defining relations of the Yangian $\Y(\gl_2)$. Thus
 $\Y(\gl_{0|2})\,\xi$ is an irreducible highest weight representation of
 $\Y(\gl_2)$ with the highest weight $(\lambda_i(-u),\lambda_{i+1}(-u))$.
 By~\eqref{eq:sp},
 \[
  \frac{\lambda_i(-u)}{\lambda_{i+1}(-u)}=\frac{P_i(-u)}{P_i(1-u)}
  =\frac{(-1)^{\deg P_i}P_i(-u)}{(-1)^{\deg P_i}P_i(1-u)},
 \]
 and $(-1)^{\deg P_i}P_i(1-u)$ is a monic polynomial in $u$ whose value
 at $u+1$ equals $(-1)^{\deg P_i}P_i(-u)$. 
By the classification theorem
for the finite-dimensional irreducible representations of $\Y(\gl_2)$ (see e.g. \cite{Tar85} and \cite[Ch.~3]{M07}), the
cyclic span $\Y(\gl_{0|2})\,\xi$ is finite-dimensional. The element
$t^{(1)}_{i+1,i}$ belongs to the image of $\Y(\gl_{0|2})$ and has weight
$-\alpha_i$, while $\Y(\gl_{0|2})\,\xi$ has only finitely many weights.
Hence $t^{(1)}_{i+1,i}$ acts nilpotently on $\Y(\gl_{0|2})\,\xi$, and in
particular on $\xi$.
\end{proof}

\begin{lemma}\label{lem:2d}
Let $L(\lambda(u))$ be the irreducible highest weight representation of
$\X(\osp_{N|2m})$ with the highest vector $\xi$. If $t^{(1)}_{m'm}$
acts nilpotently on a nonzero vector $\zeta\in L(\lambda(u))$, then it
acts nilpotently on $\xi$.
\end{lemma}

\begin{proof}
By Lemma~\ref{lem:adn} with $j=m$, the operator $\ad t^{(1)}_{m'm}$ is
locally nilpotent on $\X(\osp_{N|2m})$. Since the
representation $L(\lambda(u))$ is irreducible, we have
$L(\lambda(u))=\X(\osp_{N|2m})\,\zeta$. By Lemma~\ref{lem:prop}, the
element $t^{(1)}_{m'm}$ acts locally nilpotently on $L(\lambda(u))$, and
in particular on $\xi$.
\end{proof}

\section{Proofs of the main theorems}\label{sec:pf}

\subsection{Proof of Theorem~\ref{thm:B}}\label{sec:pfB}
Let $N=2n+1$. The necessity of the conditions is
\cite[Thm.~1.1]{MR}; see also \cite[Sec.~3.1]{MR}. Conversely, suppose
that $\lambda_m(u)/\lambda_{m+1}(u)$ is a rational function and that
conditions \eqref{eq:B1}--\eqref{eq:B4} hold. Note that the ratios $\lambda_m(u)/\lambda_{m+j}(u)$ with $j=1,\dots,n$ are rational by the rationality of $\lambda_m(u)/\lambda_{m+1}(u)$ and~\eqref{eq:B2}, which ensures that the series $\lambda^{[n]}_m(u)$ in~\eqref{eq:B4} is well defined; see Proposition~\ref{prop:or}. Let $\xi$ be the highest vector of
$V=L(\lambda(u))$. By Proposition~\ref{prop:int}, it suffices to show
that each of the elements
\[
 t^{(1)}_{m+j+1,m+j}\ (1\leqslant j<n),\qquad t^{(1)}_{m+n+1,m+n},\qquad
 t^{(1)}_{i+1,i}\ (1\leqslant i<m),\qquad t^{(1)}_{m'm}
\]
acts nilpotently on $\xi$.

For $t^{(1)}_{m+j+1,m+j}$ ($1\leqslant j<n$) and $t^{(1)}_{m+n+1,m+n}$,
choose $d\in\h$ by
\[
 \delta_i(d)=m-i+1\quad(1\leqslant i\leqslant m),\qquad
 \varepsilon_j(d)=0\quad(1\leqslant j\leqslant n).
\]
Then $\alpha_i(d)=1$ for $i=1,\dots,m$ and $\alpha_i(d)=0$ for
$i=m+1,\dots,m+n$; thus $\Pi_d=\{\alpha_{m+1},\dots,\alpha_{m+n}\}$.
By Proposition~\ref{prop:cs}(a) with $s=m$, the cyclic span
$\X(\so_{2n+1})\,\xi$ with respect to the subalgebra $\X(\so_{2n+1})$
defined by~\eqref{eq:embs} is the irreducible highest weight
$\X(\so_{2n+1})$-module with the highest weight
$(\lambda_{m+1}(u),\dots,\lambda_{m+n+1}(u))$. Conditions~\eqref{eq:B2}
and~\eqref{eq:B3} are the finite-dimensionality conditions for this
module \cite[Thm.~5.16]{AMR}, and therefore $\X(\so_{2n+1})\,\xi$ is
finite-dimensional. By~\eqref{eq:emb1}, the elements
$t^{(1)}_{m+j+1,m+j}$ and $t^{(1)}_{m+n+1,m+n}$ belong to
$\X(\so_{2n+1})$. Their weights are nonzero elements of $-Q_+$, and
$\X(\so_{2n+1})\,\xi$ has only finitely many weights. Hence these
elements act nilpotently on $\X(\so_{2n+1})\,\xi$, and in particular
on $\xi$. 

Next, condition~\eqref{eq:B1}
coincides with~\eqref{eq:sp}. By Lemma~\ref{lem:sp}, the elements
$t^{(1)}_{i+1,i}$ with $i=1,\dots,m-1$ act nilpotently on $\xi$.

It remains to consider $t^{(1)}_{m'm}$. By Proposition~\ref{prop:or} with
$j_0=n$, the $\X(\osp^{\s^{(n)}}_{2n+1|2m})$-module $V^{\s^{(n)}}$, where
$\s^{(n)}=1\dots1\,0\dots0\,1$, is a highest weight module with a highest
vector $\zeta$ and the highest weight
\[
 \big(\lambda_1(u),\dots,\lambda_{m-1}(u),\lambda^{[1]}_{m+1}(u),\dots,\lambda^{[1]}_{m+n}(u),
 \lambda^{[n]}_m(u),\lambda_{m+n+1}(u)\big).
\]
By~\eqref{eq:ord}, the elements $\epsilon_1,\dots,\epsilon_{m+n}$
associated with $\s^{(n)}$ are
$\delta_1,\dots,\delta_{m-1},\varepsilon_1,\dots,\varepsilon_n,\delta_m$.
Choose $d\in\h$ by
\[
 \delta_i(d)=n+m-i\quad(1\leqslant i<m),\qquad
 \varepsilon_j(d)=n-j+1\quad(1\leqslant j\leqslant n),\qquad
 \delta_m(d)=0.
\]
The simple roots associated with $\s^{(n)}$ are $\delta_i-\delta_{i+1}$
with $i\leqslant m-2$, the root $\delta_{m-1}-\varepsilon_1$ if
$m\geqslant2$, the roots $\varepsilon_j-\varepsilon_{j+1}$ with $j<n$,
the root $\varepsilon_n-\delta_m$, and $\alpha_{m+n}=\delta_m$. All of
them take the value $1$ at $d$, except $\delta_m$, which takes the
value $0$. Thus $\Pi_d=\{\alpha_{m+n}\}$. By
Proposition~\ref{prop:cs}(a) for the parity sequence $\s^{(n)}$ with
$s=m+n-1$, the cyclic span $\X(\osp_{1|2})\,\zeta$ is the irreducible
highest weight $\X(\osp_{1|2})$-module with the highest weight
$(\lambda^{[n]}_m(u),\lambda_{m+n+1}(u))$. By condition~\eqref{eq:B4} and
the Main Theorem of~\cite{Mo23a} (in the case of $\osp_{1|2}$), this
module is finite-dimensional; cf.~the end of \cite[Sec.~3.1]{MR}.

We have $\sigma_{\s^{(n)}}(m+n)=m$ and $(m+n)'=m+n+2$. Hence, by
\eqref{eq:vs}, the generator $t^{\s^{(n)}}_{m+n+2,m+n}(u)$ acts on $V$
as $t_{m'm}(u)$; here and below, the superscript $\s^{(n)}$ indicates
the generator series of $\X(\osp^{\s^{(n)}}_{2n+1|2m})$, and
$t^{\s^{(n)},(1)}_{ij}$ denotes the coefficient of $u^{-1}$ in
$t^{\s^{(n)}}_{ij}(u)$. By~\eqref{eq:emb1}, the element
$t^{\s^{(n)},(1)}_{m+n+2,m+n}$ belongs to the subalgebra
$\X(\osp_{1|2})$, and it has weight $-2\delta_m$. As above, it acts
nilpotently on the finite-dimensional space $\X(\osp_{1|2})\,\zeta$.
Therefore $t^{(1)}_{m'm}$ acts nilpotently on the nonzero vector
$\zeta\in V$, and so on $\xi$, by Lemma~\ref{lem:2d}.

By Proposition~\ref{prop:int}, the representation $L(\lambda(u))$ is
finite-dimensional. This completes the proof of Theorem~\ref{thm:B}.

\subsection{Proof of Theorem~\ref{thm:D}}\label{sec:pfD}
We first recall the explicit form of the condition~\eqref{eq:dd}. The proof
below uses condition~\eqref{eq:D3} only through the
definition~\eqref{eq:dd}. Let $L(\lambda(u))$ be the irreducible highest weight representation of
$\X(\osp_{2|2})$ associated with the parity sequence $10$, with the
highest weight $\lambda(u)=(\lambda_1(u),\lambda_2(u),\lambda_{2'}(u))$.
Suppose that
\[
 \lambda_1(u)=(1+\alpha_1u^{-1})\dots(1+\alpha_pu^{-1})\qquad\text{and}\qquad
 \lambda_2(u)=(1+\beta_1u^{-1})\dots(1+\beta_pu^{-1})
\]
for some $p\in\Z_{\gge 0}$, where $\alpha_i\neq\beta_j$ for all $i,j$. By
\cite[Cor.~3.5]{Mo25}, the representation $L(\lambda(u))$ is
finite-dimensional if and only if there exists a monic polynomial $P(u)$
in $u$ such that
\[
 \Big(\frac{u-1}{u+1}\Big)^p\frac{\lambda_2(u-1)\,\lambda_{2'}(u)}{\lambda_1(u)\,\lambda_1(u+1)}
 =\frac{P(u+2)}{P(u)}.
\]
If $L(\lambda(u))$ is finite-dimensional, then $\lambda_1(u)/\lambda_2(u)$
is a rational function in $u^{-1}$, and by composing $L(\lambda(u))$
with a suitable automorphism of the form~\eqref{eq:aut}, one gets a
representation whose highest weight satisfies the above assumptions;
see \cite[Remark~3.6]{Mo25}. In terms of~\eqref{eq:ab} with
$\alpha(u)=\lambda_1(u)$ and $\beta(u)=\lambda_2(u)$, the condition
$\lambda_2(u)\rightrightarrows\lambda_1(u)\leftleftarrows\lambda_{2'}(u)$
thus means that $\lambda_1(u)/\lambda_2(u)$ is rational and
\[
 \Big(\frac{u-1}{u+1}\Big)^p
 \frac{\gamma(u+1)\,\lambda_2(u-1)\,\lambda_{2'}(u)}{\gamma(u-1)\,\lambda_1(u)\,\lambda_1(u+1)}
 =\frac{P(u+2)}{P(u)}
\]
for a monic polynomial $P(u)$ in $u$. This condition is symmetric with
respect to exchanging $\lambda_2(u)\leftrightarrow\lambda_{2'}(u)$; see also
\cite[Remark~3.6]{Mo25}.

\medskip

Now let $N=2n$ with $n\geqslant2$. The necessity of the conditions of
Theorem~\ref{thm:D} is \cite[Thm.~3.7]{Mo25}. Conversely, suppose that
$\lambda_m(u)/\lambda_{m+1}(u)$ is a rational function and that
conditions \eqref{eq:D1}--\eqref{eq:D3} hold. By the rationality of $\lambda_m(u)/\lambda_{m+1}(u)$ and~\eqref{eq:D2}, the ratios $\lambda_m(u)/\lambda_{m+j}(u)$ with $j=1,\dots,n-1$ are rational, which ensures that the series $\lambda^{[n-1]}_m(u)$ in~\eqref{eq:D3} is well defined due to Proposition~\ref{prop:or}. Let $\xi$ be the highest vector of
$V=L(\lambda(u))$. By Proposition~\ref{prop:int}, it suffices to show
that each of the elements
\[
 t^{(1)}_{m+j+1,m+j}\ (1\leqslant j<n),\qquad t^{(1)}_{m+n+1,m+n-1},\qquad
 t^{(1)}_{i+1,i}\ (1\leqslant i<m),\qquad t^{(1)}_{m'm}
\]
acts nilpotently on $\xi$.

For $t^{(1)}_{m+j+1,m+j}$ ($1\leqslant j<n$) and $t^{(1)}_{m+n+1,m+n-1}$, choose $d\in\h$ by
\[
 \delta_i(d)=m-i+1\quad(1\leqslant i\leqslant m),\qquad
 \varepsilon_j(d)=0\quad(1\leqslant j\leqslant n).
\]
Then $\alpha_i(d)=1$ for $i=1,\dots,m$ and $\alpha_i(d)=0$ for
$i=m+1,\dots,m+n$. Thus $\Pi_d=\{\alpha_{m+1},\dots,\alpha_{m+n}\}$, and
note that $m\leqslant m+n-2$. By Proposition~\ref{prop:cs}(a) with
$s=m$, the cyclic span $\X(\so_{2n})\,\xi$ is the irreducible highest
weight $\X(\so_{2n})$-module with the highest weight
$(\lambda_{m+1}(u),\dots,\lambda_{m+n}(u),\lambda_{(m+n)'}(u))$.
Condition~\eqref{eq:D2} and the finite-dimensionality criterion
\cite[Thm.~5.16]{AMR} imply that this module is finite-dimensional. By
\eqref{eq:emb1}, the elements $t^{(1)}_{m+j+1,m+j}$ and
$t^{(1)}_{m+n+1,m+n-1}$ belong to $\X(\so_{2n})$, and as in the proof of
Theorem~\ref{thm:B}, they act nilpotently on $\xi$.

Next, condition~\eqref{eq:D1}
coincides with~\eqref{eq:sp}. By Lemma~\ref{lem:sp}, the elements
$t^{(1)}_{i+1,i}$ with $i=1,\dots,m-1$ act nilpotently on $\xi$.

It remains to consider $t^{(1)}_{m'm}$. By Proposition~\ref{prop:or} with
$j_0=n-1$, the $\X(\osp^{\s^{(n-1)}}_{2n|2m})$-module $V^{\s^{(n-1)}}$,
where $\s^{(n-1)}=1\dots1\,0\dots0\,1\,0$, is a highest weight module with
a highest vector $\zeta$ and the highest weight
\[
 \big(\lambda_1(u),\dots,\lambda_{m-1}(u),\lambda^{[1]}_{m+1}(u),\dots,\lambda^{[1]}_{m+n-1}(u),
 \lambda^{[n-1]}_m(u),\lambda_{m+n}(u),\lambda_{(m+n)'}(u)\big).
\]
By~\eqref{eq:ord}, the elements $\epsilon_1,\dots,\epsilon_{m+n}$
associated with $\s^{(n-1)}$ are
$\delta_1,\dots,\delta_{m-1},\varepsilon_1,\dots,\varepsilon_{n-1},\delta_m,\varepsilon_n$.
Choose $d\in\h$ by
\[
 \delta_i(d)=n+m-i-1~~(1\leqslant i<m),\quad
 \varepsilon_j(d)=n-j~~(1\leqslant j<n),\quad
 \delta_m(d)=\varepsilon_n(d)=0.
\]
The simple roots associated with $\s^{(n-1)}$ are $\delta_i-\delta_{i+1}$
with $i\leqslant m-2$, the root $\delta_{m-1}-\varepsilon_1$ if
$m\geqslant2$, the roots $\varepsilon_j-\varepsilon_{j+1}$ with
$j\leqslant n-2$, the root $\varepsilon_{n-1}-\delta_m$, and
$\alpha_{m+n-1}=\delta_m-\varepsilon_n$, $\alpha_{m+n}=\delta_m+\varepsilon_n$.
All of them take the value $1$ at $d$, except $\alpha_{m+n-1}$ and
$\alpha_{m+n}$, which take the value $0$.
Thus $\Pi_d=\{\alpha_{m+n-1},\alpha_{m+n}\}$. By
Proposition~\ref{prop:cs}(a) for the parity sequence $\s^{(n-1)}$ with
$s=m+n-2$, the cyclic span $\X(\osp_{2|2})\,\zeta$ is the irreducible
highest weight module over the extended Yangian $\X(\osp_{2|2})$
associated with the parity sequence $10$, with the highest weight
$(\lambda^{[n-1]}_m(u),\lambda_{m+n}(u),\lambda_{(m+n)'}(u))$. By
condition~\eqref{eq:D3} and the definition~\eqref{eq:dd}, this module is
finite-dimensional.

We have $\sigma_{\s^{(n-1)}}(m+n-1)=m$ and $(m+n-1)'=m+n+2$. Hence, by
\eqref{eq:vs}, the generator $t^{\s^{(n-1)}}_{m+n+2,m+n-1}(u)$ of
$\X(\osp^{\s^{(n-1)}}_{2n|2m})$ acts on $V$ as $t_{m'm}(u)$. By~\eqref{eq:emb1}, the element
$t^{\s^{(n-1)},(1)}_{m+n+2,m+n-1}$ belongs to the subalgebra
$\X(\osp_{2|2})$, and it has weight $-2\delta_m$. Therefore it acts
nilpotently on the finite-dimensional space $\X(\osp_{2|2})\,\zeta$.
Thus $t^{(1)}_{m'm}$ acts nilpotently on the nonzero vector $\zeta\in V$,
and so on $\xi$, by Lemma~\ref{lem:2d}.

By Proposition~\ref{prop:int}, the representation $L(\lambda(u))$ is
finite-dimensional. This completes the proof of Theorem~\ref{thm:D}.

\bibliography{osp_BD}

\end{document}